\documentclass[11pt, letterpaper]{article}
\usepackage[margin=1in]{geometry}
\usepackage{amssymb}
\usepackage{amsmath}
\usepackage{algorithm}
\usepackage{algpseudocode}
\usepackage{booktabs}
\usepackage{graphicx}
\usepackage{float}
\usepackage{subfigure}
\usepackage{color}
\usepackage{placeins}
\usepackage{hyperref}
\usepackage{multirow} 
\usepackage{makecell}
\usepackage{threeparttable} 
\usepackage{tikz}
\usepackage{listings}
\usepackage{xcolor}
\usepackage{comment}

\definecolor{eitblue}{rgb}{0,0,1}      
\definecolor{eitgreen}{rgb}{0,0.6,0}   
\definecolor{eitgray}{rgb}{0.5,0.5,0.5}

\usepackage{caption}
\DeclareCaptionFormat{listing}{\textsc{#1}#2#3}
\newtheorem{remark}{Remark}

\usetikzlibrary{shapes.geometric, arrows, positioning, fit, calc, backgrounds}

\definecolor{mygray}{gray}{0.6}
\newcommand{\perfdown}[1]{\ensuremath{_{\textcolor{red}{\downarrow\, #1}}}}
\newcommand{\perfup}[1]{\ensuremath{_{\textcolor{mygray}{\uparrow\, #1}}}}

\newcommand{\RG}[1]{{\color{black}{#1}}}

\newcommand{\rev}[1]{{\leavevmode\color{blue}#1}}

\title{{A Learning-Automated finite element method for electrical interface problems with an unknown flux jump}
\thanks{
We acknowledge the funding support from 
National Key R\&D Program of China 2025YFA1018700, 
National Natural Science Foundation of China No.12571436, 
the Fundamental Research Funds for the Central Universities,
National Science Foundation grants of the United States DMS-2309777 and DMS-2110833. 
}}
\author{
  Nan Zhou\thanks{Department of Mathematics, Sichuan University, Chengdu, China. \href{mailto:zhounan2@stu.scu.edu.cn}{zhounan2@stu.scu.edu.cn}}
  \and
  Xu Zhang\thanks{Department of Mathematics, Oklahoma State University, Stillwater, OK 74078, USA. \href{mailto:xzhang@okstate.edu}{xzhang@okstate.edu}}
  \and
  Ruchi Guo\thanks{Department of Mathematics, Sichuan University, Chengdu, China. \href{mailto:ruchiguo@scu.edu.cn}{ruchiguo@scu.edu.cn}}
}
\date{} 

\begin{document}
\maketitle

\begin{abstract}
In this work, we propose a finite element--neural network hybrid method for elliptic interface inverse problems, 
aiming to recover unknown interface fluxes from sparse observations. The neural network approximates the unknown interface
flux, while the FEM solver computes the corresponding solution to
the forward problem. The network is trained by minimizing the
loss between the computed solution and the observations,
with gradients obtained by automatic differentiation through
the FEM solver.
To facilitate this workflow, we develop the reconstruction algorithm based on the Learning-Automated FEM (LA-FEM) \cite{2026ZhengWeiCaoGuo},
allowing the same finite element code implemented purely by PyTorch to run on CPUs and GPUs. 
With LA-FEM, {we couple the interface flux network and the FEM solver in a single computational graph and train the network parameters end-to-end.}
The proposed framework enforces the forward problem through the FEM solver while learning the unknown interface flux from sparse data. 
Numerical experiments in two and three dimensions demonstrate accurate flux reconstruction and the computational benefit of the tensorized implementation.
\end{abstract}

\par\medskip


\section{Introduction}


Elliptic interface problems with discontinuous coefficients arise naturally in many scientific
and engineering applications where distinct materials or media are separated by an interface.
A prominent example is plasma-material interaction (PMI), which studies how a solid surface
interacts with surrounding plasma and plays a key role in aerospace exploration
\cite{2015CaoChuHeLin,2021HanHeLundZhang,2016HanWangHe,2016HanWangHeLinWang}. 
In such settings, the electric potential is governed by an elliptic equation whose coefficients reflect the dielectric properties
of different materials, and the flux jump across the interface encodes the surface charge density.
For conducting materials, especially floating conductors such as spacecraft or dust grains
immersed in plasmas, the local surface charge density is typically inaccessible to direct
measurement; only macroscopic quantities such as the total charge on the conductor surface
can be obtained. This motivates the inverse problem of recovering the unknown interface flux
from indirect observations of the potential field, which is the focus of this work.

\begin{figure}[htbp]
    \centering
\includegraphics[width=5cm,height=5cm,keepaspectratio]{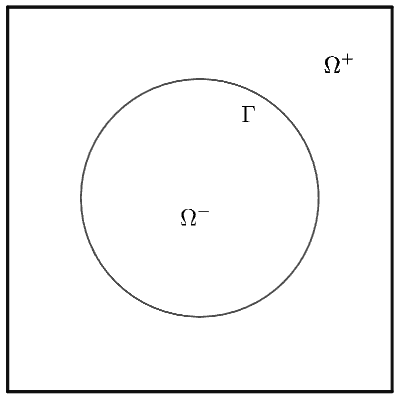}
\caption{Example of domain $\Omega$ and interface $\Gamma$.
}
\label{fig:domain}
\end{figure}

Let $\Omega$ be an open bounded domain in $\mathbb{R}^{D}$ ($D = 2$ or $3$) with {Lipschitz} boundary $\partial{\Omega}$. Assume that $\Gamma$ is a closed smooth {curve ($D=2$) or surface ($D=3$)} that separates $\Omega$ into two non-overlapping subdomains $\Omega^-$ and $\Omega^+$ such that $\overline{\Omega^+} \cup \overline{\Omega^-} =\overline{\Omega} $  and $\Omega^+ \cap \Omega^- = \emptyset$. Figure \ref{fig:domain} illustrates this geometric setup. 
A classic elliptic interface problem is given by
\begin{equation}\label{eq: elliptic}
-\nabla \cdot(\beta(x) \nabla u(x))=f(x),  ~~~\space x \in \Omega \backslash \Gamma,
\end{equation}
subject to the Dirichlet boundary condition:
\begin{equation}
u(x) = g(x),~~~\space x \in \partial\Omega,
\end{equation}
where $g$ denotes the prescribed boundary data. The homogeneous boundary
condition corresponds to the special case $g=0$.

The coefficient function $\beta$ is discontinuous across $\Gamma$, and we assume it is piecewise constant:
\begin{equation}
\beta(x) = \begin{cases}
\beta^+, & \text{for } x \in \Omega^+ \\
\beta^-, & \text{for } x \in \Omega^-
\end{cases},\qquad\beta^\pm >0.
\end{equation}
The solution $u$ satisfies the jump conditions across the interface:
\begin{equation}\label{eq: jump}
[u]_{\Gamma}\triangleq u^{+}-u^{-}=q, \quad\left[\beta u_n\right]_{\Gamma}\triangleq \beta^{+} u_n^{+} - \beta^{-} u_n^{-} = -\sigma,
\end{equation}
where $u_n=\nabla u \cdot \boldsymbol{n}$ and $\boldsymbol{n}$ is the unit normal pointing from $\Omega^-$ to $\Omega^+$.
The same formulation applies when the interface meets the Dirichlet boundary, provided that $q=g^+-g^-$ on $\overline{\Gamma}\cap\partial\Omega$, where $g^\pm$ are the one-sided limits of the boundary data.
Given sufficient regularity of the jump data $q$ and $\sigma$, the forward interface problem \eqref{eq: elliptic}-\eqref{eq: jump} is well-posed and can be solved by standard numerical methods, such as the finite element method \cite{1998ChenZou, 2008BrennerScott} or immersed finite element methods \cite{2015LinLinZhang,2021GuoZhang}.


As stated above, in many scenarios, including plasma-material interaction \cite{2021HanHeLundZhang,2022LundHeZhangHan,2016HanWangHeLinWang}, 
{the flux jump $\sigma$ cannot be directly measured, whereas the potential jump $q$ is assumed to be known throughout this paper (e.g., $q=0$ when the potential is continuous across the interface)}. Thus, flux identification for elliptic interface problems is crucial for understanding the physical interaction.
While other types of elliptic inverse problems have been extensively studied, such as coefficient identification \cite{2006Calderon,1986Yeh,2020GuoJiang,2023GuoCaoChenICLR} and source identification \cite{2019HinzeQuyen,guo2025warm}, this work specifically targets the recovery of interface flux conditions.

Mathematically, we formulate this flux identification task as a PDE-constrained optimization problem. Our goal is to find the optimal flux $\sigma^*$ that minimizes the mismatch between the simulated solution and the observed data:
$$
\sigma^* = \underset{\sigma}{\text{argmin}} ~\mathcal{J}(\sigma), ~~~~
\mathcal{J}(\sigma) \triangleq \frac{1}{N} \sum_{i=1}^{N} | \hat u(\boldsymbol{x}_i; \sigma) - {u}_i |^2,
$$
subject to the forward interface problem \eqref{eq: elliptic}-\eqref{eq: jump}. 
Here, $\{{u}_i\}_{i=1}^N$ denotes the sparse observed data at $N$ sample points $\{x_i\}_{i=1}^N$, and $\hat u(x_i; \sigma)$ represents the simulated solution at these points obtained by solving the forward problem with a flux $\sigma$.
{We note that this problem is ill-posed in general: finitely many observations cannot uniquely determine an arbitrary function $\sigma$ on $\Gamma$, so the minimizer of $\mathcal{J}$ is not unique. In this work, the flux is therefore sought within a family of functions parameterized by a neural network, and prior information such as the total charge on the interface is incorporated as regularization.}

Elliptic inverse problems are commonly treated as PDE-constrained optimization problems with regularization. Total variation regularization has been used to identify discontinuous coefficients and distributed sources \cite{2003ChanTai,2019HinzeQuyen}, while shape optimization and fixed-mesh immersed finite element methods have been developed for recovering unknown interfaces \cite{2020GuoLinLin2,2005BURGEROSHER}. Augmented Lagrangian methods provide another approach to enforce the PDE constraint and identify discontinuous parameters \cite{1999ChenZou,2013HegemannCantareroRichardsonTeran}. These methods require repeated numerical solutions of the governing equations, and their implementations depend on the particular model, discretization, and regularization.

Deep learning has also been introduced for PDE-based inverse problems. 
A widely used approach is PINN \cite{2019PINN,2021DeepXDE,2020cPINN,2021PINNGradient,2021PINNFailure}.
In addition, variational approaches minimize energy, least-squares, or weak residual functionals, as in the Deep Ritz, Deep Nitsche, deep least-squares, hp-VPINN, and weak adversarial methods \cite{2018DeepRitz,2021DeepNitsche,2020DeepLeastSquares,2021hpVPINN,2020WAN,2022GuoWuYuZhou,2025RigantiZhuCaiTorquato}.
Neural operators such as DeepONet and the Fourier neural operator learn mappings between function spaces \cite{2021DeepONet,2021FNO,2020GraphNeuralOperator,2021MWNO,2023UNO,2023NeuralOperator,2026CaoGuoHuangLiu}. 
 These methods provide different ways to approximate PDE solutions or solution operators. 
 In standard PINNs, boundary and interface conditions are usually included as penalty terms in the loss function. 

To retain the flexibility of neural-network parameterizations while enforcing the governing equations through a numerical solver, 
hybrid methods combine deep learning with traditional numerical discretizations. 
In such methods, the governing equations are partially or fully enforced at the discrete level by numerical schemes such as the finite element method (FEM). 
Along this direction, typical examples include Torch-FEniCS \cite{torchfenics} that exposes FEniCS models as PyTorch modules,  Magnum.np \cite{magnumnp} that implements finite-difference solvers directly in PyTorch, 
and PyTorch-FEA \cite{torchfea} that provides autograd-enabled finite element analysis for biomechanics. 
These frameworks demonstrate the use of automatic differentiation in numerical solvers, 
but some challenges still remain in tensorizing finite element computation, organizing function spaces and integrators,
and efficient connection with neural networks,

To address these challenges, in \cite{2026ZhengWeiCaoGuo} the authors developed a FEM--NN hybrid framework, referred to as Learning-Automated FEM (LA-FEM).
LA-FEM integrated into FEALPy~\cite{2017WeiHuang} is designed for problems that require the integration of finite element solvers with neural-network parameterizations, 
and has been successfully integrated in operator learning. 
In this work, we extend this LA-FEM framework to the considered inverse problem in a PDE-constrained formulation.



We develop a hybrid computation strategy that uses a neural network to parameterize the unknown flux $\sigma$ while {enforcing the PDE and boundary conditions at the discrete level} through a FEM solver. This approach is fundamentally different from standard physics-informed methods that rely on residual-based soft constraints. 
The Tensorized LA-FEM on PyTorch ensures both the forward solver accuracy and efficiency.
Our method also demonstrates robustness and high data efficiency. Accurate reconstruction of the interface flux is achieved with as only a few sparse observation points. These results show that the proposed LA-FEM framework can effectively recover the unknown interface flux from limited state observations while retaining the physical consistency provided by the FEM-based forward solver.

The remaining of this paper is organized as follows. 
Section 2 elaborates the forward elliptic interface problem. 
Section 3 shows the proposed hybrid method. 
Section 4 provides several numerical experiments to demonstrate the effectiveness, accuracy, and robustness.


\section{Problem setup}

In this section, we formulate the forward and inverse problems as well as their discretization.
For simplicity, we consider homogeneous Dirichlet boundary data in the formulation below. We use $H^1(\Omega)$ for the standard Sobolev space and $H_0^1(\Omega)$ for its subspace of functions with zero trace on $\partial\Omega$. Nonhomogeneous Dirichlet data can be treated by a standard boundary lifting.
We write the $L^2$ inner products on $\Omega$ and $\Gamma$ as
\begin{equation}
(v, w)_{\Omega} = \int_\Omega v w \,\mathrm{d} x, \quad \forall v, w \in L^2(\Omega),
~~~
\text{and}
~~~
\langle v, w\rangle_{\Gamma} = \int_{\Gamma} v w \,\mathrm{d} s, \quad \forall v, w \in L^2(\Gamma).
\end{equation}

\subsection{The forward problem and its discretization}
\label{sec: forward_problem}

We assume throughout this section that the potential jump $q$ is known and the Dirichlet boundary condition is homogeneous, whereas the flux jump $\sigma$ is unknown. Let us first recall the standard weak form and the FEM discretization.
Let $H^1(\Omega^-\cup\Omega^+)$ denote the broken Sobolev space of functions whose restrictions to $\Omega^-$ and $\Omega^+$ belong to $H^1(\Omega^-)$ and $H^1(\Omega^+)$, respectively. For a given potential jump $q$, we define the affine trial space
\begin{equation}
\mathbb V_q = \left\{w\in H^1(\Omega^-\cup\Omega^+):
[w]_\Gamma=q,\quad w=0\ \text{on }\partial\Omega\right\},
\end{equation}
and the homogeneous test space $\mathbb V_0 =H_0^1(\Omega)$.
For functions in the broken Sobolev space, we define
\begin{equation}
a(w,v)= \int_{\Omega^- \bigcup \Omega^+}\beta \nabla w \cdot\nabla v \,\mathrm{d}x.
\end{equation}
The weak formulation is to find $u\in\mathbb V_q$ such that
\begin{equation}
\label{eq: weak_form}
a(u,v) = (f,v)_\Omega + \langle \sigma,v\rangle_\Gamma,
\qquad
\forall v\in\mathbb V_0.
\end{equation}
For $q=0$, the affine trial space reduces to the homogeneous space, i.e., $\mathbb V_q=\mathbb V_0=H_0^1(\Omega)$.

We now discretize this unified variational problem using an
interface-fitted finite element method. Let $\mathcal T_h$ be a quasi-uniform simplicial mesh fitted to the
interface, with mesh size $h = \max_{T\in\mathcal T_h} \operatorname{diam}(T).$ The discrete interface $\Gamma_h$ consists of element edges in two dimensions or element faces in three dimensions and separates the discrete subdomains $\Omega_h^-$ and $\Omega_h^+$.
{We denote by $\Omega_h$ the polygonal or polyhedral domain covered by $\mathcal T_h$, so that $\overline\Omega_h=\overline\Omega_h^-\cup\overline\Omega_h^+$.
In the discrete problem, the coefficient $\beta$ is understood as the piecewise constant function taking the values $\beta^\pm$ on $\Omega_h^\pm$.}

We introduce the broken piecewise-linear finite element space
\begin{equation}
\mathbb V_h^b = \left\{v_h:\ v_h|_{\overline\Omega_h^\pm}\in C^0(\overline\Omega_h^\pm),\quad
v_h|_T\in P_1(T)\quad\forall T\in\mathcal T_h\right\}.
\end{equation}
Let $q_h$ be the finite element approximation of the known jump data on $\Gamma_h$. The discrete affine trial space and homogeneous test space are
\begin{equation}
\begin{aligned}
\mathbb V_{h,q_h}
&=\left\{w_h\in\mathbb V_h^b:\ [w_h]_{\Gamma_h}=q_h,\quad
w_h=0\ \text{on } {\partial\Omega_h}\right\},\\
\mathbb V_{h,0}
&=\left\{v_h\in\mathbb V_h^b:\ [v_h]_{\Gamma_h}=0,\quad
v_h=0\ \text{on } {\partial\Omega_h}\right\},
\end{aligned}
\end{equation}
where $q_h$ is simply a linear interpolation of $q$ on piecewise linear interface $\Gamma_h$.
The discrete bilinear form is
\begin{equation}
a_h(w_h,v_h)=\sum_{T\in\mathcal T_h}\int_T\beta\nabla w_h\cdot\nabla v_h\,\mathrm{d}x.
\end{equation}

The (unknown) flux is parameterized by a neural network $\sigma_{\boldsymbol\theta}$.
Then, the discrete variational problem is to find $u_h(\boldsymbol\theta)\in\mathbb V_{h,q_h}$ such that
\begin{equation}
\label{eq: discrete_weak}
a_h(u_h(\boldsymbol\theta),v_h)
= (f,v_h)_{\Omega_h} + \langle
\sigma_{\boldsymbol\theta},v_h
\rangle_{\Gamma_h},
\qquad \forall v_h\in\mathbb V_{h,0},
\end{equation}

Let $\{\phi_j\}_{j=1}^{N_h}$ be the nodal basis of $\mathbb V_{h,0}$, and let $\{z_k\}_{k=1}^{N_\Gamma}$ denote the interface nodes. The prescribed potential jump is imposed strongly by setting
\begin{equation}
\label{eq: nodal_jump}
u_h^+(z_k;\boldsymbol\theta)=u_h^-(z_k;\boldsymbol\theta)+q_h(z_k),
\qquad k=1,\ldots,N_\Gamma.
\end{equation}
Denote by $\mathbf U(\boldsymbol\theta)$ the vector of independent nodal unknowns after imposing these relations and the homogeneous Dirichlet boundary condition.
By eliminating the constrained nodal values in \eqref{eq: discrete_weak}, we obtain the following linear algebraic system:
\begin{equation}
\label{eq: matrix_form}
\mathbf A\mathbf U(\boldsymbol\theta) =\mathbf F+\mathbf b_\Gamma(\boldsymbol\theta).
\end{equation}

Here $\mathbf{A}$ is the stiffness matrix with entries
$\mathbf{A}_{ij} = a_h(\phi_j,\phi_i)$.
The vector $\mathbf F$ contains the source and prescribed-jump contributions, with entries
\begin{equation}
\label{eq: load_vector}
F_i=(f,\phi_i)_{\Omega_h}
-\sum_{k=1}^{N_\Gamma}q_h(z_k)\,a_h(\eta_k^+,\phi_i),
\end{equation}
where $\eta_k^+$ is the nodal basis function on $\Omega_h^+$ associated with $z_k$, extended by zero to $\Omega_h^-$.
The vector $\mathbf b_\Gamma(\boldsymbol\theta)$
represents the interface load vector with entries $[\mathbf b_\Gamma(\boldsymbol\theta)]_i=\langle\sigma_{\boldsymbol\theta},\phi_i\rangle_{\Gamma_h}.$ 

Since $\mathbf A$ and $\mathbf F$ are independent of $\boldsymbol\theta$, 
the trainable parameters enter the forward problem only through $\mathbf b_\Gamma(\boldsymbol\theta)$. 
Therefore, a differentiable linear solver allows the gradient of the discrete data-misfit
functional to be propagated through the FEM to the neural-network parameters.

\subsection{The inverse formulation}
\label{sec:inverse_problem}

The inverse problem aims to reconstruct the unknown interface flux jump function $\sigma(x)$ from sparse measurement data of the solution $u(x)$. More specifically, it can be formulated as an optimization problem that seeks the optimal flux $\sigma_{\boldsymbol{\theta}}^*$ to minimize the mismatch between the simulated and observed data via the least-squares functional:

\begin{equation}\label{eq:loss_lafem}
    {\boldsymbol{\theta}}^* = \underset{\boldsymbol{\theta}}{\text{argmin}} ~\mathcal{J}(\sigma_{\boldsymbol{\theta}}), \quad
    \mathcal{J}(\sigma_{\boldsymbol{\theta}}) \triangleq \frac{1}{N} \sum_{i=1}^{N} \frac{ | u_h(x_i;\boldsymbol{\theta}) - {u}_i |^2 }{a^2 u^2_i + b^2},
\end{equation}
where $u_i$ represents the observational data at the measurement location $x_i$, 
and {$a$ and $b$ are nonnegative hyper-parameters, chosen such that $a^2u_i^2+b^2>0$ for all $i$, which normalize the $i$-th residual by a combination of a relative scale $a|u_i|$ and an absolute scale $b$; the choice $a=0$, $b=1$ recovers the unweighted misfit stated in the Introduction}.
It is important to emphasize that the predicted solution
$u_h(x_i;\boldsymbol{\theta})$ is not directly parameterized by the neural
network; rather, it is obtained by solving the discrete finite element system
\eqref{eq: matrix_form}.

Since the forward solution is computed
by the FEM solver, {$u_h(\cdot\,;\boldsymbol{\theta})$ satisfies the discrete weak
form \eqref{eq: discrete_weak} and the Dirichlet boundary condition by construction, up to the
accuracy of the linear solver; its deviation from the solution of the continuous problem
\eqref{eq: weak_form} with the same flux is the finite element discretization error}. This is significantly different from PINN-type methods,
where the forward solution is directly parameterized by a neural network and
the PDE and boundary residuals must be included as penalty terms in the loss
function; see Remark~\ref{rem_PINN} for details.

\begin{remark}
\label{rem_PINN}
A typical PINN-type loss function takes the composite form
\begin{equation}\label{eq: loss_pinn}
    \mathcal{L}_{PINN} = \mathcal{L}_{data} + \lambda_1 \mathcal{L}_{PDE} + \lambda_2 \mathcal{L}_{BC},
\end{equation}
where $\mathcal{L}_{PDE}$ and $\mathcal{L}_{BC}$ penalize violations of the governing equation and boundary conditions at collocation points. These terms act as \textit{soft constraints}, meaning that the physics constraints are only approximately satisfied upon convergence.
\end{remark}

In the proposed LA-FEM framework, the inverse problem is formulated as a \textit{PDE-constrained optimization} problem. Instead of treating physical laws as soft penalty terms within an unconstrained loss function, our framework enforces the governing equation and boundary conditions as \textit{hard constraints} at the discrete level through the forward FEM solver.
Consequently, the residual terms $\mathcal{L}_{PDE}$ and $\mathcal{L}_{BC}$ are
not included in our loss function \eqref{eq:loss_lafem}. Since the forward
solution is computed by the FEM solver, the governing equation and boundary
conditions are satisfied at the discrete level by construction. 

\subsection{Regularization}

{As noted in Section 1, the $N$ point observations alone do not determine the interface flux uniquely, and the neural-network parameterization does not by itself remove this non-uniqueness. It is therefore useful to incorporate additional prior information through regularization.}
Although local PDE residuals are unnecessary, we can still leverage global physical laws to construct a more robust loss function and enhance reconstruction accuracy. In plasma-material interaction problems, when the interface $\Gamma$ represents
the surface of an isolated conductor, the total surface charge may be known
\textit{a priori}. 
This provides an integral constraint
\begin{equation}
\label{eq_flux_constraint}
\int_{\Gamma} \sigma(s) \,\mathrm{d}s = Q_{\Sigma},
~~~
\text{and}
~~~
R_c(\sigma) = \left| Q_{\Sigma} - \int_{\Gamma} \sigma(\boldsymbol{x}) \,\mathrm{d}s \right|^2.
\end{equation}
The total regularization is then defined as
\begin{equation}
\label{eq_reg}
R(\boldsymbol{\theta}) = R(\boldsymbol{\theta};\sigma,u) := R_c(\sigma) + R_{\mathrm{wd}}(\theta). 
\end{equation}


The preceding formulation leads to a FEM-NN hybrid reconstruction strategy through the optimization problem:
\begin{equation}
\begin{split}
\label{eq: total_loss}
    \boldsymbol{\theta}^* = \underset{\boldsymbol{\theta}}{\text{argmin}} ~ \mathcal{L}(\boldsymbol{\theta}), 
    \quad \text{where} & \quad \mathcal{L}(\boldsymbol{\theta}) = \mathcal{J}(\sigma_{\boldsymbol{\theta}}) + \lambda R({\boldsymbol{\theta}})\\
    \text{subject to} & \quad \mathbf{U}(\boldsymbol{\theta}) = \mathbf{A}^{-1}(\mathbf{F} + \mathbf b_\Gamma(\boldsymbol{\theta})).
    \end{split}
\end{equation}
where $\lambda > 0$ is a weighting parameter that balances the trade-off between fitting the observation data and satisfying the global flux conservation constraint. 
In fact, when noise appears, some extra regularization terms must be included in $R$, which will be discussed in details in Section \ref{sec:measurement_distance}.
In this section, we shall treat $R$ as an abstract regularization.
The effect of this global conservation regularization term on the reconstruction accuracy is investigated {numerically in Experiments~I and~II, where reconstructions with and without this term are compared}.
It is worthwhile to point out that adding such a regularization term in the loss function may significantly {improve the reconstruction accuracy}.



\section{A FEM-NN hybrid reconstruction strategy}
\label{sec:algorithm}


To solve this PDE-constrained optimization problem, gradient-based algorithms require the gradient of the total loss function with respect to the neural network parameters, namely $\nabla_{\boldsymbol{\theta}}\mathcal{L}$, which can be formally expressed by the chain rule as:

\begin{equation}\label{eq: chain_rule}
    \frac{\partial \mathcal{L}}{\partial \boldsymbol{\theta}} = \frac{\partial \mathcal{L}}{\partial \boldsymbol{U}} \cdot \frac{\partial \boldsymbol{U}}{\partial \boldsymbol{\theta}} + \lambda \frac{\partial R(\sigma_{\boldsymbol{\theta}})}{\partial \boldsymbol{\theta}}.
\end{equation}
Based on this chain rule, the following subsections discuss the AD-based training strategy and the tensorized finite element implementation underlying LA-FEM.

\begin{figure}[H]
    \centering
    \input{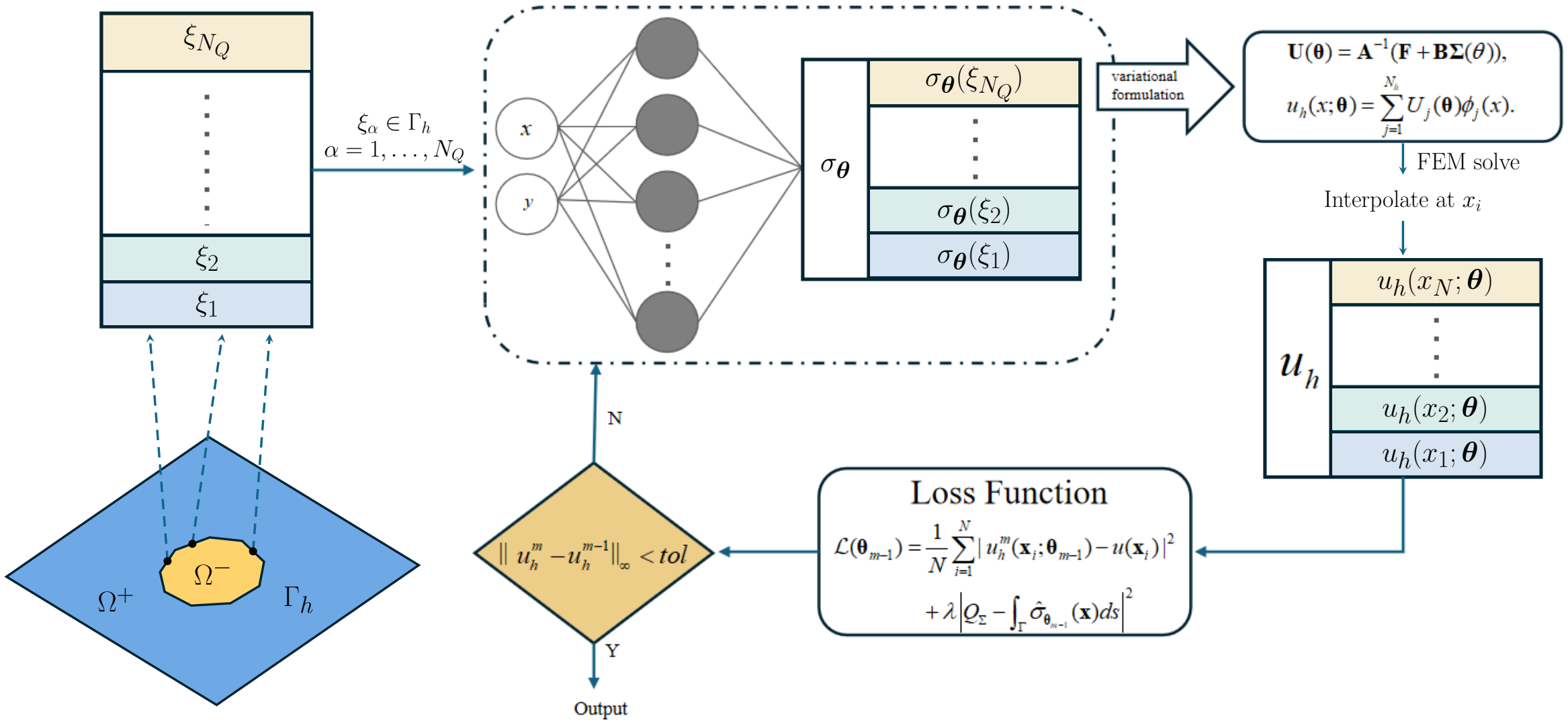}
    \caption{Schematic illustration of the proposed FEM-NN hybrid reconstruction strategy based on the LA-FEM framework. 
    {Here $\xi_\alpha$ denotes an evaluation point and $x_i$ a measurement location.}}
    \label{fig:Framework}
\end{figure}

\subsection{Training strategy}

In the chain rule \eqref{eq: chain_rule}, one of the computational difficulties
is the term $\frac{\partial \boldsymbol{U}}{\partial \boldsymbol{\theta}}$. 
This term describes the sensitivity of the FEM solution with respect to the neural network parameters. 
Explicitly forming this sensitivity matrix is usually computationally expensive, since it would require solving one sensitivity problem for each trainable parameter.
Here, following classical PDE-constrained optimization methods, we employ the adjoint state method (ASM)~\cite{2009HinzePinnauUlbrichUlbrich}, 
which avoids explicitly constructing the sensitivity matrix. 

Let us briefly describe the computational procedure.
Consider the discrete forward problem written in residual form as
$$
\mathbf G(\mathbf U,\boldsymbol\theta) = \mathbf A\mathbf U - \mathbf F - \mathbf b_\Gamma(\boldsymbol\theta) = \mathbf 0.
$$
Differentiating this equation with respect to $\boldsymbol{\theta}$ gives
\begin{equation}
\label{eq_Gd}
\mathbf A \frac{\partial \mathbf U}{\partial \boldsymbol{\theta}} - \frac{\partial \mathbf b_\Gamma}{\partial \boldsymbol{\theta}} = \mathbf 0.
\end{equation}
Introduce an adjoint variable $\boldsymbol{p}$ satisfying
$$
\mathbf A^T\boldsymbol{p} = \left( \frac{\partial \mathcal L}{\partial \mathbf U} \right)^T.
$$
Multiplying \eqref{eq_Gd} by $\boldsymbol{p}^T$ from the left then gives
$\frac{\partial \mathcal L}{\partial \mathbf U} \frac{\partial \mathbf U}{\partial \boldsymbol{\theta}} = \boldsymbol{{p}}^T\frac{\partial \mathbf b_\Gamma}{\partial \boldsymbol{\theta}}$.
Substituting this expression into \eqref{eq: chain_rule} gives
$$
\frac{\partial \mathcal L}{\partial \boldsymbol{\theta}}
=\boldsymbol{{p}}^T\frac{\partial \mathbf b_\Gamma}{\partial \boldsymbol{\theta}}
+\lambda\frac{\partial R(\sigma_{\boldsymbol{\theta}})}{\partial \boldsymbol{\theta}}.
$$
This shows that the gradient can be evaluated by solving one adjoint system and differentiating the interface load and regularization terms, without explicitly constructing the full sensitivity matrix.

In fact, the ASM manually derives the backward sensitivity propagation for the discrete PDE system, 
while reverse-mode AD performs an analogous operation automatically on the computational graph through vector-Jacobian products. 
 It differentiates the implemented discrete solver and continues the gradient propagation through the neural-network parameterization of the interface flux. 
 This feature is particularly suitable for the proposed LA-FEM framework, where the FEM solver, interface flux discretization, loss evaluation, and neural network are integrated into a unified tensor-computing pipeline. 
The discussion above explains how the gradient is computed in the proposed FEM-NN hybrid strategy. 
The complete reconstruction workflow is summarized in Figure~\ref{fig:Framework} and Algorithm~\ref{alg:lafem_inverse}.

\begin{algorithm}[H]
\caption{LA-FEM Algorithm for Elliptic Interface Inverse Problem}
\label{alg:lafem_inverse}
\begin{algorithmic}[1]
\Require Observations $\{(x_i,u_i)\}_{i=1}^N$; problem data and an interface-fitted mesh $\mathcal T_h$; prescribed potential jump $q_h$; loss parameters $a$, $b$, and $\lambda$; regularizer $R$; tolerance $tol$; maximum number of iterations $M_{\max}$.
\Ensure Reconstructed interface flux $\sigma_{\boldsymbol\theta}$ and finite element solution $u_h(\boldsymbol\theta)$.
\State Assemble the parameter-independent matrix $\mathbf A$ and vector $\mathbf F$, and initialize $\boldsymbol\theta$.
\For{$m=0,1,\ldots,M_{\max}-1$}
    \State Evaluate $\sigma_{\boldsymbol\theta}$ on $\Gamma_h$ and assemble $\mathbf b_\Gamma(\boldsymbol\theta)$.
    \State Solve $\mathbf A\mathbf U(\boldsymbol\theta)=\mathbf F+\mathbf b_\Gamma(\boldsymbol\theta)$ and recover $u_h^m=u_h(\boldsymbol\theta)\in\mathbb V_{h,q_h}$.
    \State Evaluate $\mathcal L(\boldsymbol\theta)=\mathcal J(\sigma_{\boldsymbol\theta})+\lambda R(\sigma_{\boldsymbol\theta})$ using \eqref{eq:loss_lafem} and \eqref{eq: total_loss}.
    \If{$m\geq 1$ \textbf{and} $\|u_h^m-u_h^{m-1}\|_\infty<tol$}
        \State \textbf{break}
    \EndIf
    \State Compute $\nabla_{\boldsymbol\theta}\mathcal L(\boldsymbol\theta)$ by automatic differentiation through the finite element solve.
    \State Update $\boldsymbol\theta$ using the selected gradient-based optimizer.
\EndFor
\State Evaluate the final flux and solve \eqref{eq: matrix_form} for $u_h(\boldsymbol\theta)$.
\State \Return $\sigma_{\boldsymbol\theta}$ and $u_h(\boldsymbol\theta)$.
\end{algorithmic}
\end{algorithm}


\subsection{FEM based on tensor computing}
\label{subsec: tensorized_fem}

In this subsection, we will show how LA-FEM implements FEM based on tensor computing. Let $\mathcal{T}_h=\{{T^e}\}_{e=1}^{N_e}$ be a simplicial mesh of the computational domain $\Omega$, where $N_e$ denotes the number of elements. Each element ${T^e}$ is a $D$-dimensional simplex with vertices $\{{\boldsymbol{v}_m^e}\}_{m=0}^{D}$. 
Here we shall discuss our formulation for general polynomial degree $p$.  
Then, we denote by $K = \binom{D+p}{D}$ the number of local degrees of freedom. 

Let $\widehat{T}$ be the reference simplex and let $\{\widehat{\phi}_k\}_{k=1}^{K}$ be the local basis functions defined on $\widehat{T}$. 
We use barycentric coordinates $\boldsymbol{\lambda}=(\lambda_0,\ldots,\lambda_D)$ on the reference element, and express the basis functions $\widehat{\phi}_k$ as polynomials in these coordinates.
For each physical element ${T^e}$, the affine mapping from $\widehat{T}$ to ${T^e}$ can be expressed as
$
\boldsymbol{x} = \sum_{m=0}^{D} \lambda_m {\boldsymbol{v}_m^e}.
$
Then, the physical basis functions are obtained by pullback from the reference
element,
$$
{\phi_k^e}(\boldsymbol{x}) = \widehat{\phi}_k({\boldsymbol{\lambda}^e}(\boldsymbol{x})), \qquad k=1,\ldots,K.
$$
Here,
${\boldsymbol{\lambda}^e}(\boldsymbol{x})= ({\lambda_0^e}(\boldsymbol{x}),\ldots,{\lambda_D^e}(\boldsymbol{x}))$
denotes the barycentric coordinate map on the physical element ${T^e}$.
Barycentric coordinate values are preserved under the affine mapping, so ${\boldsymbol{\lambda}^e}(\boldsymbol{x})=\boldsymbol{\lambda}$ for corresponding reference and physical points. The coordinate map ${\boldsymbol{\lambda}^e}$ and its physical gradients depend on the element geometry. 

One key step in stiffness matrix assembly is the evaluation of the physical gradients
$\nabla {\phi_k^e}$. Let
$\{(\boldsymbol{\lambda}_q,\widehat{w}_q)\}_{q=1}^{N_q}$ denote a quadrature
rule on the reference simplex, where $\boldsymbol{\lambda}_q$ is the
barycentric coordinate vector of the $q$-th quadrature point and
$\widehat{w}_q$ is the corresponding quadrature weight. Since the same barycentric coordinate vectors $\{\boldsymbol{\lambda}_q\}_{q=1}^{N_q}$ are used for all physical elements, the reference-gradient tensor is independent of the element index and is defined by
$$
\widehat{G}_{q k m} = \frac{\partial \widehat{\phi}_k}{\partial \lambda_m} ({\boldsymbol{\lambda}^e} ({\boldsymbol{x}_q^e})) = \frac{\partial \widehat{\phi}_k}{\partial \lambda_m} (\boldsymbol{\lambda}_q), \qquad \widehat{G} \in \mathbb{R}^{N_q \times K \times (D+1)}.
$$
Therefore, the reference-gradient tensor $\widehat{G}_{qkm}$ is independent of the element index $e$ and needs to be computed only once on the reference simplex. Similarly, for each physical element, we define the geometric tensor
$$
G^e_{m d}  = \frac{\partial {\lambda_m^e}}{\partial x_d}{, \qquad G} \in \mathbb{R}^{N_e \times (D+1) \times D},
$$
where $d=1,\ldots,D$ denotes the spatial coordinate direction. Since the
mesh geometry varies from element to element, 
{$G$ contains the element batch dimension $e$.}

By the chain rule, the physical gradient of the $k$-th local basis function on
the $e$-th element at the $q$-th quadrature point is
$$
{\Phi^e_{q k d}} := \frac{\partial {\phi_k^e}}{\partial x_d} ({\boldsymbol{x}_q^e}) = \sum_{m=0}^{D} \frac{\partial \widehat{\phi}_k}{\partial \lambda_m} (\boldsymbol{\lambda}_q) \frac{\partial {\lambda_m^e}}{\partial x_d} = \sum_{m=0}^{D} \widehat{G}_{q k m} G^e_{m d} .
$$
By Einstein summation, this tensor contraction is written as
$
{\Phi^e_{q k d}} = \widehat{G}_{q k m} G^e_{m d} , \Phi \in \mathbb{R}^{N_e \times N_q \times K \times D}.
$
In PyTorch, this operation can be conveniently implemented by the following code
$$
\texttt{Phi = torch.einsum("qkm, emd->eqkd", G\_hat, G)}.
$$
Thus, the gradients of all local basis functions on all elements are computed
simultaneously without explicitly looping over elements in Python. 

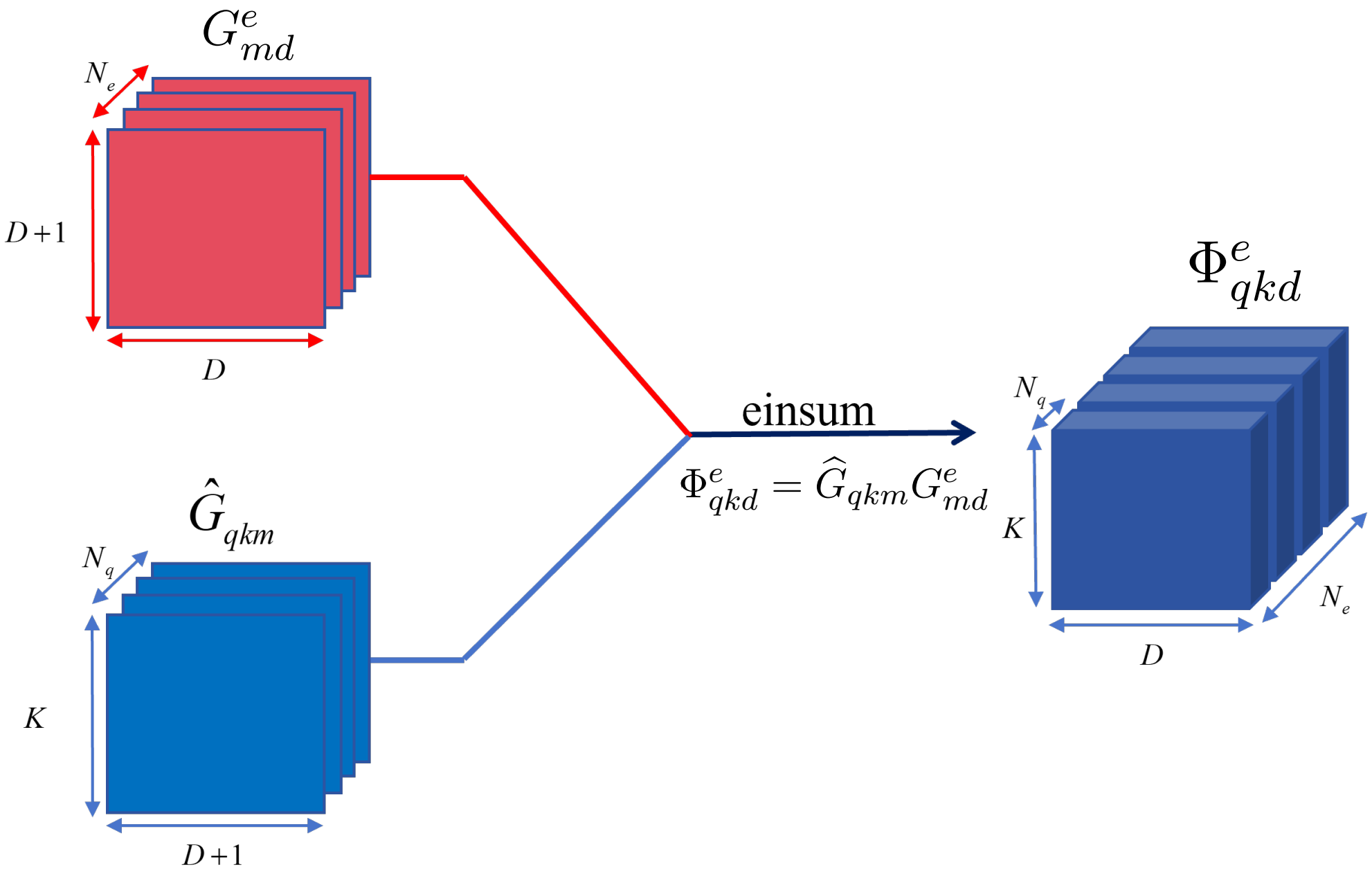
\begin{figure}[H]
    \centering
    \begin{tikzpicture}
        \node[anchor=south west,inner sep=0] (diagram) at (0,0)
            {\includegraphics[width=0.8\textwidth]{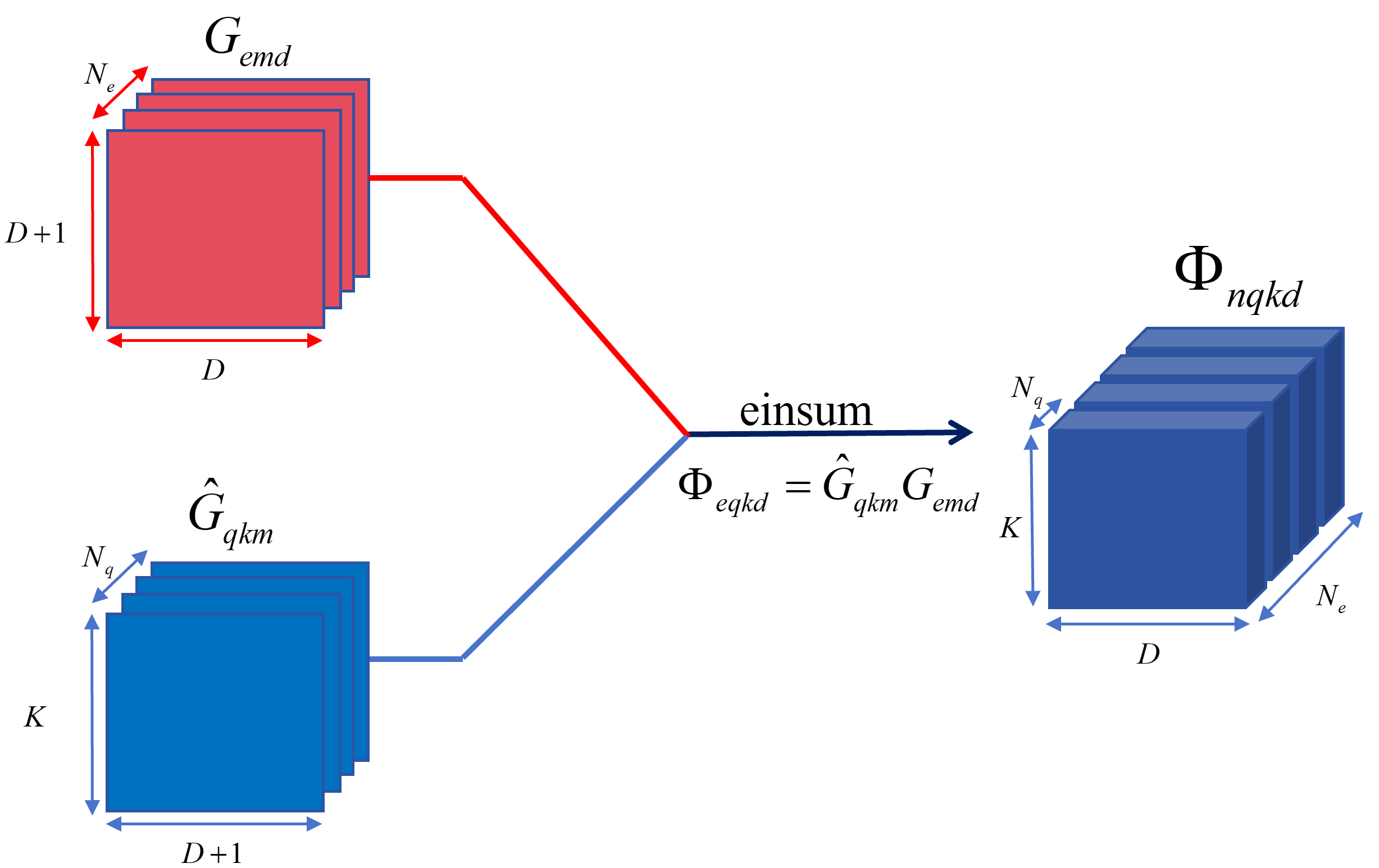}};
        \begin{scope}[x={(diagram.south east)},y={(diagram.north west)}]
            \fill[white] (0.140,0.920) rectangle (0.230,0.995);
            \fill[white] (0.493,0.395) rectangle (0.720,0.485);
            \fill[white] (0.830,0.630) rectangle (0.970,0.735);
            \node[inner sep=0,text=black] at (0.180,0.957)
                {\resizebox{0.055\textwidth}{!}{$G^e_{md}$}};
            \node[inner sep=0,text=black] at (0.603,0.440)
                {\resizebox{0.180\textwidth}{!}{$\Phi^e_{qkd}=\widehat{G}_{qkm}G^e_{md}$}};
            \node[inner sep=0,text=black] at (0.900,0.682)
                {\resizebox{0.068\textwidth}{!}{$\Phi^e_{qkd}$}};
        \end{scope}
    \end{tikzpicture}
    \caption{Flowchart of shape function gradient generation using einsum.}
    \label{fig:einsum}
\end{figure}

We next consider the stiffness matrix. For the elliptic interface problem, the
local stiffness matrix on element ${T^e}$ is given by
$$
A^e_{i k} = \int_{{T^e}} \beta(\boldsymbol{x}) \nabla {\phi_k^e}(\boldsymbol{x}) \cdot \nabla {\phi_i^e}(\boldsymbol{x})\, d\boldsymbol{x}, \qquad 1\leq i,k\leq K .
$$
With numerical quadrature, this integral is approximated by
$$
A^e_{i k} \approx \sum_{q=1}^{N_q} \sum_{d=1}^{D} {w_q^e} \, \beta({\boldsymbol{x}_q^e}) \, {\Phi^e_{q i d}}
{\Phi^e_{q k d}},
$$
where ${w_q^e}$ denotes the physical quadrature weight on an element ${T^e}$. With
${C_q^e} := {w_q^e}\beta({\boldsymbol{x}_q^e})$,
the batched local stiffness tensor can be written compactly as
$$
A^e_{i k} \approx {C_q^e} {\Phi^e_{q i d}} {\Phi^e_{q k d}},
$$
where repeated indices $q$ and $d$ are summed over. In tensor notation, this contraction produces
$
A^{\mathrm{loc}} \in \mathbb{R}^{N_e \times K \times K}.
$
The corresponding PyTorch operation can be written as
$$
\texttt{A\_loc = torch.einsum("er,erja,eria->eij", C, Phi, Phi)}.
$$
This is the central tensorized assembly step: all local stiffness matrices are computed in one batched operation.


In summary, the tensorized FEM implementation replaces element-wise numerical
integration and local matrix construction by batched tensor contractions. The
element batch dimension is explicitly retained, while quadrature, basis, and
spatial dimensions are contracted using operations such as
\texttt{einsum}. This formulation reduces the reliance on explicit Python loops,
supports execution on tensor backends such as PyTorch, and provides the
computational foundation for the end-to-end differentiable LA-FEM framework.

In this work, LA-FEM couples the neural network $\sigma_{\boldsymbol\theta}$ with the finite element solver to reconstruct the unknown interface flux from sparse potential observations.
The prescribed potential jump $q_h$ and Dirichlet boundary condition are imposed strongly as in Section~\ref{sec: forward_problem}.
The following three features support this reconstruction.

\begin{enumerate}
    \item \textbf{Differentiable Operations via Tensor Computing}:
    The interface integrator evaluates $\sigma_{\boldsymbol\theta}$ at quadrature points on $\Gamma_h$ and assembles $\mathbf b_\Gamma(\boldsymbol\theta)$.
    The differentiable solver then computes $\mathbf U(\boldsymbol\theta)$ from \eqref{eq: matrix_form}.
    PyTorch's AD engine propagates the data-misfit gradient through these operations to $\boldsymbol\theta$ and differentiates the total-charge regularization term in \eqref{eq: total_loss}, providing the gradient required for training.

    \item \textbf{Parallel GPU Acceleration}:
    The tensorized assembly in Section~\ref{subsec: tensorized_fem} enables parallel computation of element contributions on GPUs.
    On a fixed mesh, $\mathbf A$ and $\mathbf F$ can be assembled once, while the interface load and forward solution are recomputed as $\sigma_{\boldsymbol\theta}$ changes.
    GPU execution supports these repeated computations, with the benefit on refined meshes examined in Section~\ref{sec: test for la-fem}.

    \item \textbf{Backend Manager for Tensor Computing}:
    FEALPy's Backend Manager provides a common interface for NumPy and PyTorch.
    For the present reconstruction, we select the PyTorch backend so that the interface load, FEM solution, and neural network use compatible tensors and remain connected for AD.
    The same high-level FEM code can then run on CPUs or GPUs.
\end{enumerate}

By combining neural network parameterization with a differentiable FEM solver, LA-FEM establishes a closed-loop reconstruction framework. The neural network predicts the interface flux, the FEM solver enforces the governing PDE and boundary conditions at the discrete level, and the AD engine propagates the loss gradient through the entire computational pipeline. This provides an end-to-end differentiable approach for elliptic interface inverse problems while retaining the physical consistency of the finite element discretization.
Implementation details are given in Appendix~\ref{app:bm_module}.

An additional advantage of this hybrid formulation is that the neural network only approximates the unknown flux on the interface, while the finite element solver computes the potential in the bulk domain.
This allows the use of a relatively small network and makes L-BFGS practical, since the memory and vector operations required for its limited-memory curvature updates scale with the number of trainable parameters.
By exploiting curvature information from successive parameter and gradient differences, L-BFGS can accelerate convergence compared with the first-order Adam optimizer.
The numerical results in Figure~\ref{fig:exp1_results} and Tables~\ref{tab:Tab4-3} and~\ref{tab:Tab4-8} support this choice: L-BFGS exhibits smoother loss decay in Experiment I and achieves fewer optimization iterations and lower flux reconstruction errors in both Experiments I and II (Sections~\ref{sec:Experiment I} and~\ref{section: Experiment II}), with shorter training times in most of the reported settings.
These results motivate the use of L-BFGS as the default optimizer for the proposed reconstruction framework.




\section{Numerical Experiments}
\label{sec: numerical_experiment}

In this section, we present several numerical experiments to validate the feasibility and accuracy of the proposed LA-FEM approach for elliptic interface
inverse problems. 
The experiments include cases in both two and three spatial dimensions with analytic and tynthetic data.
Our implementation is based on the FEM module within the FEALPy software package and \RG{PyTorch}. Unless otherwise indicated, the experiments are conducted on a machine equipped with an Intel Core i5-12490F CPU and an NVIDIA GeForce RTX 4060 Ti GPU.

Here, we consider two commonly used optimizers, Adam and L-BFGS. 
The performance of these two optimizers is compared in the numerical experiments.
In the problems considered in this paper, L-BFGS generally achieves faster convergence and smaller final errors than Adam. 
Therefore, L-BFGS is used as the default optimizer in the following experiments, while the comparison with Adam is presented in the numerical results.

To quantitatively assess the reconstruction accuracy, we evaluate both the
error of the finite element solution $u_h$ and the error of the reconstructed
interface flux. For the state variable, we consider the following norms. 

The energy norm error is defined by
$$\left\|u-u_h\right\|_E:=\sqrt{a(u-u_h,u-u_h)}=\left( \beta^- \left\|\nabla\left(u^{-}-u_h^{-}\right)\right\|_{0, \Omega^{-}}^2
+
\beta^+ \left\|\nabla\left(u^{+}-u_h^{+}\right)\right\|_{0, \Omega^{+}}^2\right)^{1 / 2}.$$
We also consider the norms of $\left\|u-u_h\right\|_{\infty}$ and $\|u-u_h\|_{0, \Omega}$.
%
For the reconstructed interface flux, we evaluate the error at a set of interface points $\{\boldsymbol{x}_i\}_{i=1}^{N_s}$.
In most cases, relative errors are used, since they reduce the influence of the
magnitude of the exact flux. When the exact flux contains zeros on the
interface, pointwise relative errors may become unstable, and absolute errors
are also reported.
Thus, the \RG{mean, root mean square, and maximum relative errors at the interface points} are defined by
$$
\sigma_{E,1} = \frac{1}{N_s} \sum_{i=1}^{N_s} \frac{\left|\sigma(\boldsymbol{x}_i)
-\widehat{\sigma}(\boldsymbol{x}_i)\right|}{\left|\sigma(\boldsymbol{x}_i)
\right|+\epsilon};
~~
\sigma_{E,2}=\left(\frac{1}{N_s}\sum_{i=1}^{N_s}\frac{\left|\sigma(\boldsymbol{x}_i)-\widehat{\sigma}(\boldsymbol{x}_i)\right|^2}{\left|\sigma(\boldsymbol{x}_i)\right|^2+\epsilon^2}\right)^{1/2};
~~
\sigma_{E,\infty} = \max_{1\leq i\leq N_s} \frac{ \left| \sigma(\boldsymbol{x}_i)
- \widehat{\sigma}(\boldsymbol{x}_i) \right| }{ \left| \sigma(\boldsymbol{x}_i) \right| + \epsilon
}.
$$Here, $\epsilon>0$ is a small constant, for example $10^{-3}$, used to avoid division by zero.


\RG{For comparison, we approximate the unknown flux by piecewise constants on the fitted interface and use FEM for the state.
We refer to this method as Vanilla FEM.}
In particular, let $\{E_j\}_{j=1}^m$ be the ordered edges of the fitted
interface $\Gamma_h$, with $\ell_j=|E_j|$ and
$\sigma_h|_{E_j}=c_j$. Write $\boldsymbol c=(c_j)_{j=1}^m$ and
$\boldsymbol\ell=(\ell_j)_{j=1}^m$. We use the measurement locations
$\{x_i\}_{i=1}^N$ and observational data $\{u_i\}_{i=1}^N$ introduced in
Section~\ref{sec:inverse_problem}. Let $u_{h,0}=u_h(\,\cdot\,;\boldsymbol 0)$
denote the FEM solution corresponding to zero interface flux. Since the
discrete forward problem is linear in the flux, eliminating the nodal unknowns
$\mathbf U$ in~\eqref{eq: matrix_form} gives
\[
u_h(x_i;\boldsymbol c)=u_{h,0}(x_i)+(\mathbf H\boldsymbol c)_i,
\qquad i=1,\ldots,N,
\]
where $\mathbf H=(H_{ij})\in\mathbb R^{N\times m}$ is the observation-response
matrix: $H_{ij}$ is the change in the predicted value at $x_i$ induced by a
unit flux coefficient on $E_j$. Accordingly, define the shifted data vector
$\boldsymbol t=(u_i-u_{h,0}(x_i))_{i=1}^N\in\mathbb R^N$. For
$j=1,\ldots,m-1$, let $d_j=(\ell_j+\ell_{j+1})/2$ be the distance {along $\Gamma_h$} between
the midpoints of the adjacent edges $E_j$ and $E_{j+1}$, and define
$\mathbf D\in\mathbb R^{(m-1)\times m}$ by
$(\mathbf D\boldsymbol c)_j=c_{j+1}-c_j$ and the smoothing matrix
$\mathbf L=\mathbf D^T\operatorname{diag}(d_1^{-1},\ldots,d_{m-1}^{-1})
\mathbf D\in\mathbb R^{m\times m}$ for regularization. Since
$\boldsymbol\ell^T\boldsymbol c=\int_{\Gamma_h}\sigma_h\,\mathrm ds$, we
let $Q_{\Sigma,h}$ denote the discrete counterpart of the prescribed total flux
$Q_\Sigma$ in~\eqref{eq_flux_constraint}. 
For the Vanilla FEM reconstruction, we use the unweighted data misfit ($a=0$ and $b=1$ in~\eqref{eq:loss_lafem})
and set the conservation weight to $\lambda=0.01$.
We consider the following equation for reconstruction
\begin{equation}
\label{eq:fem_regularized_reconstruction}
\begin{aligned}
\left(\frac{\mathbf H^T\mathbf H}{N}
+\lambda\boldsymbol\ell\boldsymbol\ell^T+\alpha\mathbf L\right)
\boldsymbol c_\alpha
&=\frac{\mathbf H^T\boldsymbol t}{N}
+\lambda Q_{\Sigma,h}\boldsymbol\ell.
\end{aligned}
\end{equation}
The three terms correspond to the observation mismatch, violation of the discrete total-flux constraint, and edge-to-edge oscillation, respectively. 
The smoothing parameter $\alpha>0$ is selected by the discrepancy principle using
a coarse/fine estimate of the forward discretization error. The reconstructed
flux is $\widehat\sigma_h|_{E_j}=(\boldsymbol c_\alpha)_j$.


\subsection[Computational efficiency of LA-FEM]{\RG{Computational efficiency of} LA-FEM}
\label{sec: test for la-fem}

{In this subsection, we compare the computational efficiency of LA-FEM using NumPy on CPU and PyTorch on GPU.
FEALPy's Backend Manager (BM) allows the same high-level FEM code to use either backend.
Setting \texttt{bm.set\_backend('pytorch')} switches from the default NumPy backend to PyTorch, enabling tensor operations compatible with GPU execution and automatic differentiation.
Similar tensorization has been used in electrical impedance tomography~\RG{\cite{2026ZhengWeiCaoGuo}}; implementation details are given in Appendix~\ref{app:bm_module}.}

\begin{table}[H]
\centering
\caption{Average computational time per forward solve using NumPy on CPU and PyTorch on GPU. The speedup is computed as the ratio of NumPy time to PyTorch time.}
\label{tab:gpu_acc_timing}

\renewcommand{\arraystretch}{1.1}
\begin{tabular}{ccccccc}
\toprule
\multirow{2}{*}{Mesh size $h$}
& \multicolumn{2}{c}{\RG{Time (s)} (NumPy)}
& \multicolumn{2}{c}{\RG{Time (s)} (PyTorch)}
& \multicolumn{2}{c}{Speedup} \\
\cmidrule(lr){2-3} \cmidrule(lr){4-5} \cmidrule(lr){6-7}
& Assembly & Solver
& Assembly & Solver
& Assembly & Solver \\
\midrule
0.5
& 0.00613 & 0.00467
& 0.01999 & 0.04206
& $0.31\times$ & $0.11\times$ \\

0.25
& 0.01681 & 0.03816
& 0.01955 & 0.08119
& $0.86\times$ & $0.47\times$ \\

0.125
& 0.06600 & 0.50736
& 0.02203 & 0.17523
& $3.00\times$ & $2.90\times$ \\

0.0625
& 0.29673 & 9.33065
& 0.02868 & 0.36951
& $10.35\times$ & $25.25\times$ \\
\bottomrule
\end{tabular}
\end{table}

\begin{figure}[H]
    \centering
    \includegraphics[width=0.4\linewidth]{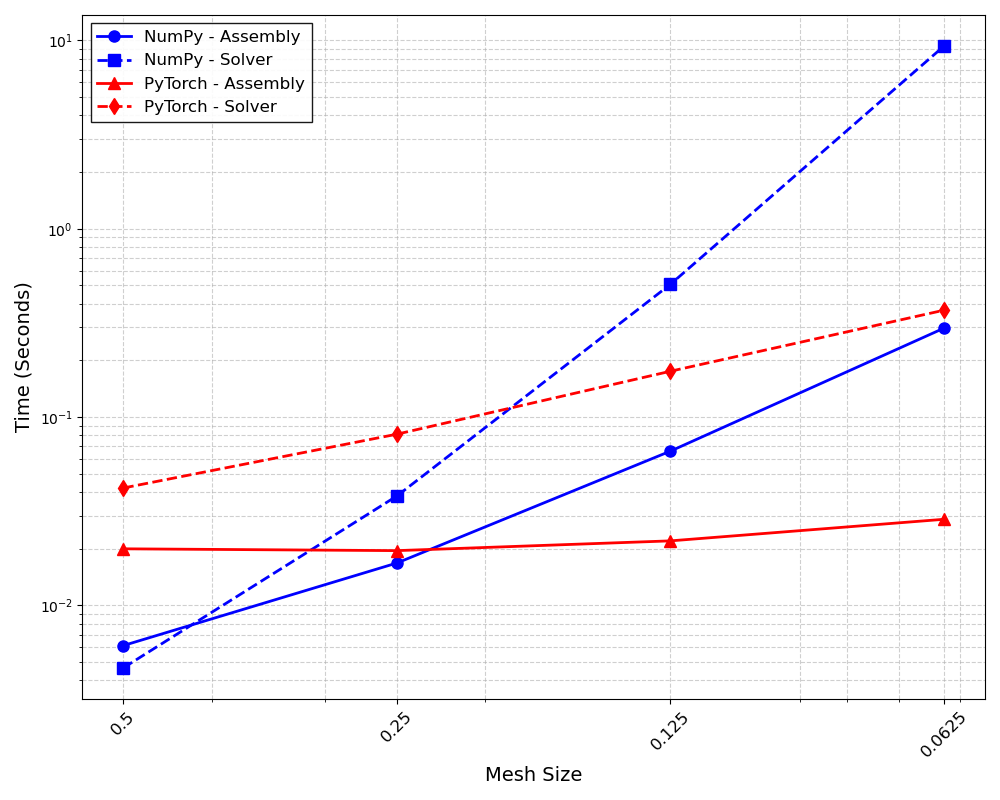}
    \caption{ Log-log plot of computational time for the matrix assembly and linear solver stages. The tensorized LA-FEM implementation on GPU using PyTorch is compared with the CPU implementation using NumPy. }
    \label{fig: gpu_acc_exp1}
\end{figure}

{To mimic the repeated forward solves in inverse reconstruction, we solve the forward problem in Section~\ref{sec:Experiment I} 300 times for each mesh size.
Table~\ref{tab:gpu_acc_timing} and Figure~\ref{fig: gpu_acc_exp1} report the average time per run for matrix assembly and the linear solve.}
The GPU implementation is less efficient on coarse meshes due to kernel launch and data-management overhead.
With mesh refinement, both assembly and the linear solve become substantially faster than with NumPy on CPU.
This is particularly useful for the repeated forward solves required in interface flux reconstruction.

\subsection{Experiment I: Grounded Conducting Cylinder}
\label{sec:Experiment I}

We begin our numerical experiments with a benchmark problem in \cite{2015CaoChuHeLin}
in electrostatics: a grounded conducting cylinder placed in a uniform
external electric field. We choose a bounded computational domain
$\Omega=(1,10)\times(-10,10)$ that intersects a cylinder of \RG{radius} $a$.
A uniform external electric field of magnitude $E_0$ is applied along the $x$-direction.
Let $ D = \left\{ (x,y)\in\mathbb R^2: x^2+y^2<a^2 \right\}$
denote the two-dimensional cross-section of the cylinder. Accordingly, the interface is \RG{the circular arc} $\Gamma=\partial D\cap\Omega$ \RG{with endpoints on $x=1$}. The governing equation is the Laplace equation with Dirichlet boundary conditions:

\begin{equation}
\label{eq: exp1}
\begin{cases}
-\Delta u = 0, & \text{in } \Omega\backslash \Gamma, \\
u=g, & \text{on }\partial\Omega, \\
\end{cases}
\end{equation}
where the boundary function $g$ is prescribed as the trace of the
following analytical solution:
\begin{equation}\label{eq: exact_solution_exp1}
u^+(x,y) = -E_0 x + \frac{E_0 a^2 x}{x^2+y^2}, \quad u^-(x, y) = 0.
\end{equation}
The corresponding induced surface charge density is $\sigma(x,y) = \frac{2 E_0 x}{a}$.
In our simulation, we set the parameters as $E_0=1$ and $a=2.1$. 
The interface $\Gamma$ separates the domain into the interior $\Omega^-$ and the exterior $\Omega^+$ . 
The total flux constraint $Q_{\Sigma}$ is computed by integrating the exact flux over the interface $\Gamma$. 


\begin{figure}[H] 
\centering 
\subfigure[]{
        \label{fig:adam_sol}
        
        \includegraphics[width=0.26\textwidth]{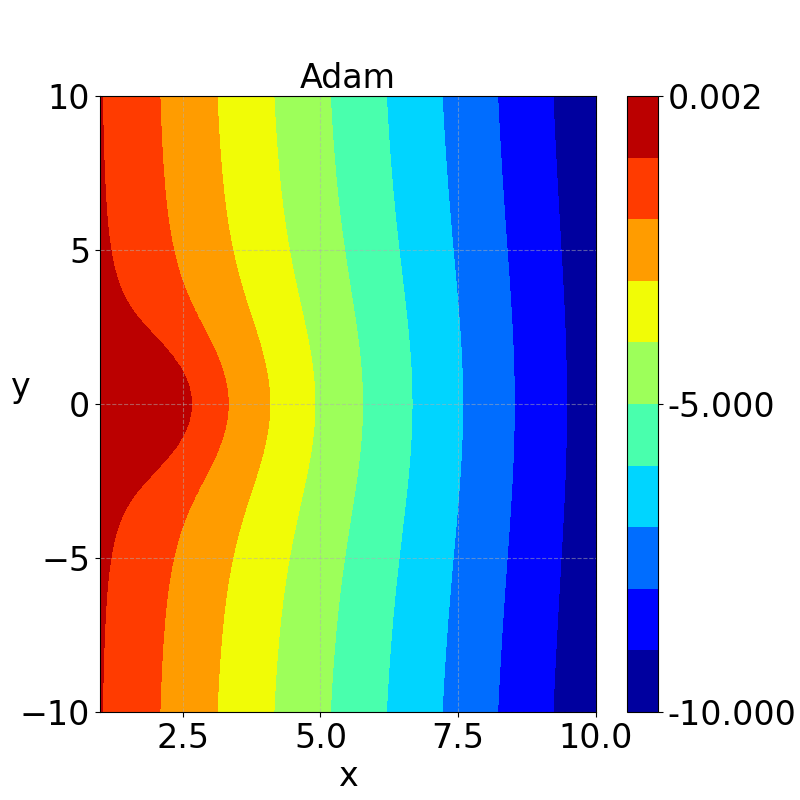}
    }
    \hfill
    \subfigure[]{
        \label{fig:adam_err}
        \includegraphics[width=0.26\textwidth]{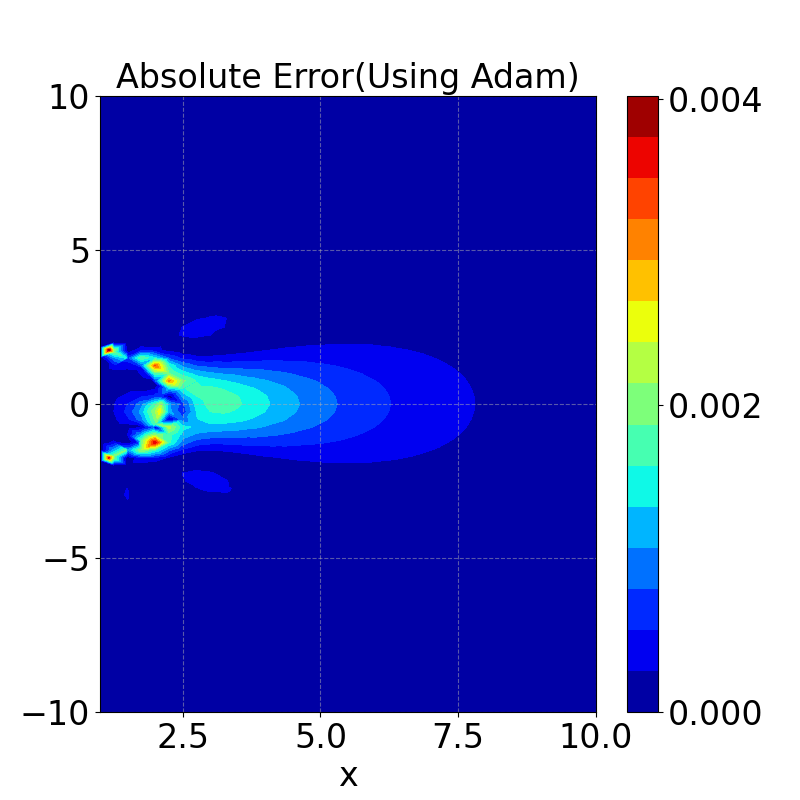}
    }
    \hfill
    \subfigure[]{
        \label{fig:exact}
        \includegraphics[width=0.26\textwidth]{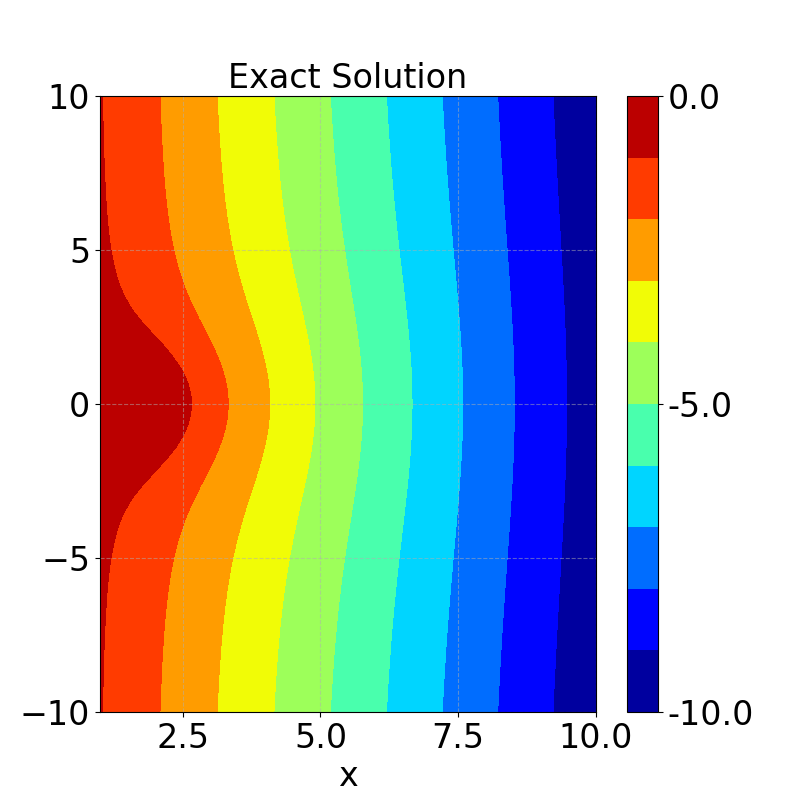}
    }
    \\

\subfigure[]{
        \label{fig:lbfgs_sol}
        \includegraphics[width=0.26\textwidth]{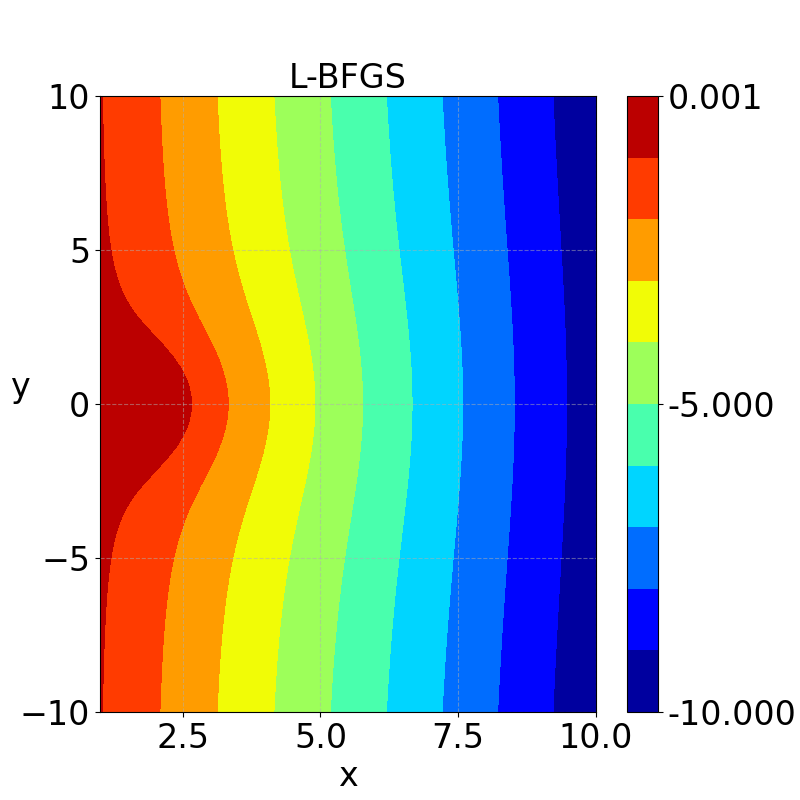}
    }
  \hfill
  \subfigure[]{
        \label{fig:lbfgs_err}
        \includegraphics[width=0.26\textwidth]{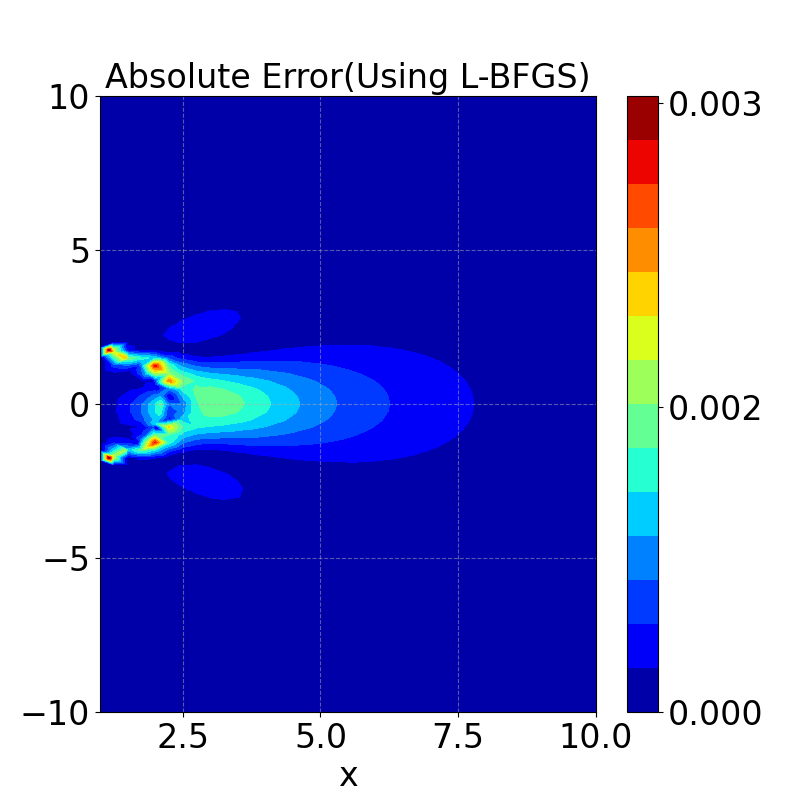}
    }
  \hfill
  \subfigure[]{
      \label{fig:loglog}
        \includegraphics[width=0.26\textwidth]{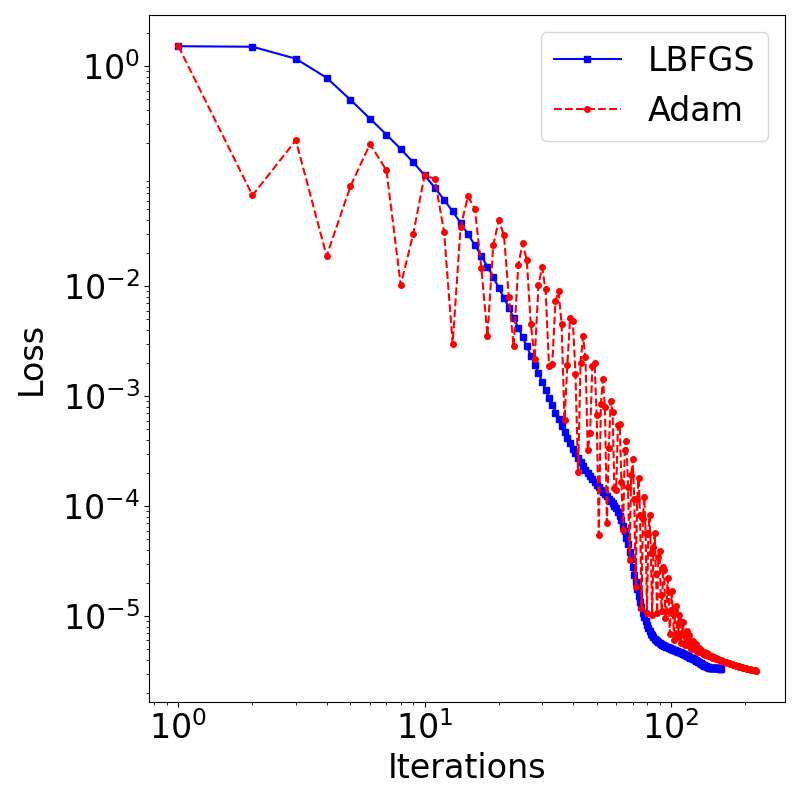}
        
}
\caption{Reconstruction results, error distributions, and loss convergence for Experiment I. 
The subfigures show: \textbf{(a)} the numerical solution $u_h$ obtained by Adam; 
\textbf{(b)} the absolute error $|u-u_h|$ for Adam; 
\textbf{(c)} the exact solution $u$; 
\textbf{(d)} the numerical solution $u_h$ obtained by L-BFGS; 
\textbf{(e)} the absolute error $|u-u_h|$ for L-BFGS; and 
\textbf{(f)} the loss convergence histories of Adam and L-BFGS.}
\label{fig:exp1_results}
\end{figure}

We compare the reconstruction results obtained by Adam and L-BFGS under several mesh sizes and stopping tolerances. Figure~\ref{fig:exp1_results} shows one representative case with $h=0.25$ and $tol=10^{-5}$, including the numerical solutions, absolute error distributions, exact solution, and loss curves.
Compared with Adam, L-BFGS gives smaller errors shown in Table \ref{tab:Tab4-3} and a more stable convergence behavior shown in Figure~\ref{fig:exp1_results}(f). The loss curve of Adam exhibits stronger oscillations during training, 
whereas L-BFGS decreases the loss more smoothly and reaches a lower loss within fewer iterations. 


We also compare the proposed LA-FEM with the standard FEM with regularization given in \eqref{eq:fem_regularized_reconstruction}.
The reconstruction results are shown in Table~\ref{tab:exp1_lafem_fem}.
Here, we run the Vanilla FEM method to the residual tolerance of $10^{-9}$.
\RG{The smallest maximum relative flux error in this comparison is $0.029409$ for LA-FEM and $0.077374$ for Vanilla FEM.}

\begin{table}[H]
\centering
\caption{Comparison of computational cost and relative flux reconstruction errors using Adam and L-BFGS under different mesh sizes and stopping tolerances for Experiment I. 
}
\label{tab:Tab4-3}

\renewcommand{\theadfont}{\normalsize\bfseries} 
\setlength{\tabcolsep}{4.5pt}
\begin{tabular}{cclllll}
\toprule 
\RG{$tol$} & Mesh size & Optimizer & Time \RG{(s)} $\downarrow$ & Iterations $\downarrow$ & $\sigma_{E,1}$ $\downarrow$ & $\sigma_{E,\infty
}$ $\downarrow$ \\
\midrule 

\multirow{4}{*}[-0.5ex]{$1 \times 10^{-3}$} 
& \multirow{2}{*}{0.5} 
& Adam & $0.67$ & 61 & $0.0339316$ & $0.328727$ \\
& & L-BFGS
& 0.69\perfup{2.99\%}
& 60\perfdown{1.64\%} 
& 0.0224846\perfdown{33.74\%} 
& 0.110931\perfdown{66.26\%} \\
\cmidrule(l){2-7} 

& \multirow{2}{*}{0.25} 
& Adam & $7.32$ & 62 & $0.0263845$ & $0.215457$ \\
& & L-BFGS
& 7.33\perfup{0.14\%}
& 60\perfdown{3.23\%} 
& 0.0216752\perfdown{17.85\%} 
& 0.122643\perfdown{43.08\%} \\
\midrule

\multirow{4}{*}[-0.5ex]{$1 \times 10^{-4}$} 
& \multirow{2}{*}{0.5} 
& Adam & $1.41$ & 144 & $0.0248731$ & $0.213450$ \\
& & L-BFGS 
& 1.24\perfdown{12.06\%}
& 100\perfdown{30.56\%} 
& 0.0173200\perfdown{30.37\%} 
& 0.072686\perfdown{65.95\%} \\
\cmidrule(l){2-7} 

& \multirow{2}{*}{0.25} 
& Adam & $16.06$ & 130 & $0.0121075$ & $0.067559$ \\
& & L-BFGS 
& 11.99\perfdown{25.34\%}
& 100\perfdown{23.08\%} 
& 0.0063493\perfdown{47.56\%} 
& 0.031303\perfdown{53.66\%} \\
\midrule

\multirow{2}{*}{$1 \times 10^{-5}$} 

& \multirow{2}{*}{0.25} 
& Adam & $27.70$ & 222 & $0.0090091$ & $0.059378$ \\
& & L-BFGS 
& 20.35\perfdown{26.53\%}
& 160\perfdown{27.93\%} 
& 0.0074269\perfdown{17.56\%} 
& 0.029409\perfdown{50.48\%} \\

\bottomrule
\end{tabular}
\end{table}

\begin{table}[H]
\centering
\begin{threeparttable}
\caption{Comparison of LA-FEM with a conventional reconstruction approach for Experiment I. }
\label{tab:exp1_lafem_fem}
\small
\setlength{\tabcolsep}{10pt}
\begin{tabular}{cclr}
\toprule
$tol$ & DoFs & Method & $\sigma_{E,\infty}$ \\
\midrule
$10^{-3}$ & \multirow{2}{*}{792} & LA-FEM (L-BFGS)
& 0.110931 \\
$10^{-4}$ & & LA-FEM (L-BFGS)
& 0.072686 \\
\midrule
$10^{-3}$ & \multirow{3}{*}{$3\,022$} & LA-FEM (L-BFGS)
& 0.122643 \\
$10^{-4}$ & & LA-FEM (L-BFGS)
& 0.031303 \\
$10^{-5}$ & & LA-FEM (L-BFGS)
& 0.029409 \\
\midrule
--- & $11\,800$ & Vanilla FEM \tnote{a}
& 0.077374 \\
--- & $46\,632$ & Vanilla FEM \tnote{a}
& 0.078143 \\
--- & $185\,440$ & Vanilla FEM \tnote{a}
& 0.086663 \\
--- & $739\,516$ & Vanilla FEM \tnote{a}
& 0.079755 \\
\bottomrule
\end{tabular}
\end{threeparttable}
\end{table}

\noindent\textbf{Effect of the conservation regularization (CR)}.
Next, we test the effect of the global CR term \eqref{eq_flux_constraint} on the reconstruction of the interface flux. 
The purpose is to examine whether the known global physical information can improve the accuracy of the recovered flux distribution. 
\RG{In the Dirichlet forward problem, integrating the prescribed flux jump over $\Gamma$ gives $Q_\Sigma$.
In the inverse problem, an independently known value of $Q_\Sigma$ provides an integral constraint on the unknown flux jump.}
The results are summarized in Table~\ref{tab:regularization_exp1}.
With the CR term, \RG{all three relative error measures} decrease.
This is even more significant for the $L^\infty$ case.
It indicates that the conservation constraint indeed provides effective additional information for the flux reconstruction. 

\begin{table}[H]
  \centering
  \caption{Comparison of reconstruction results with and without CR for Experiment I. Relative errors are reported for the reconstructed interface flux. 
  }
  \label{tab:regularization_exp1}

  \renewcommand{\theadfont}{\normalsize\bfseries}
  \begin{tabular}{clllll}
  \toprule 
  
  Model & Time \RG{(s)} $\downarrow$ & Iterations$\downarrow$ &
  $\sigma_{E,1}$ $\downarrow$ &
  $\sigma_{E,\infty}$ $\downarrow$ &
  $\sigma_{E,2}$ $\downarrow$ \\
  \midrule
  No CR 
  & 19.47
  & 151 
  & 0.0183 
  & 0.1345 
  & 0.0314 \\

  CR 
  & \textbf{17.85}\perfdown{8.3\%} 
  & \textbf{140}\perfdown{7.3\%} 
  & \textbf{0.0081}\perfdown{55.7\%} 
  & \textbf{0.0366}\perfdown{72.8\%} 
  & \textbf{0.0108}\perfdown{65.6\%} \\
  \bottomrule
  \end{tabular}
\end{table}


\subsection{Experiment II: Spherical Interface}
\label{section: Experiment II}

In this subsection, we consider a three-dimensional spherical interface problem to test the capability of the proposed method for higher-dimensional geometry. 
The computational domain is defined as $\Omega=[1,5]\times[-5,5]\times[-5,5]$, and the exact solution is constructed as follows:
\begin{equation}
u^+ = -x -y -z + \frac{2.1^2(x+y+z)}{x^2+y^2+z^2}, \qquad u^-=0.
\end{equation}
The interface $\Gamma$ is the spherical cap $\{\phi=0\}\cap\Omega$ with rim on $x=1$, \RG{where} $\phi(x,y,z) = x^2+y^2+z^2-(2.1)^2$.

Table~\ref{tab:Tab4-7} presents the convergence history \RG{of} the L-BFGS optimizer with mesh size $h=0.4$ and tolerance $tol=10^{-3}$. \RG{The reported quantities decrease overall. At the 140th objective evaluation, the maximum nodal change from the preceding state is} $3.61\times 10^{-4}$, and the \RG{mean squared potential at the interface nodes with $\phi\leq 0$ is} $2.13\times 10^{-4}$.

\begin{table}[H] 
  \centering  
  \caption{Convergence history of the \RG{L-BFGS optimizer} for Experiment II ($h=0.4$, $tol=10^{-3}$). \RG{Here $u_h^m$ denotes the state at the $m$th objective evaluation, with $u_h^0=0$.}}
  \begin{tabular*}{0.95\linewidth}{@{\extracolsep{\fill}}llll}
    \toprule
    \RG{Evaluation $m$} & \RG{$\left\|u_h^m-u_h^{m-1}\right\|_{\infty}$} & $\left\|u-u_h\right\|_{E}$ & \RG{Mean squared potential} \\
    \midrule
1 & $1.411800 \times 10^{1}$ & $7.389052 \times 10^{0}$ & $9.150393 \times 10^{-1}$ \\

20 & $5.299106 \times 10^{-2}$ & $3.495555 \times 10^{0}$ & $1.272672 \times 10^{-1}$ \\

40 & $8.002020 \times 10^{-3}$ & $1.822995 \times 10^{0}$ & $1.619308 \times 10^{-3}$ \\

60 & $1.109251 \times 10^{-3}$ & $1.676615 \times 10^{0}$ & $6.638326 \times 10^{-4}$ \\

80 & $1.573744 \times 10^{-3}$ & $1.680530 \times 10^{0}$ & $5.758739 \times 10^{-4}$ \\

100 & $1.351902 \times 10^{-3}$ & $1.670405 \times 10^{0}$ & $3.421862 \times 10^{-4}$ \\

120 & $1.106822 \times 10^{-3}$ & $1.666251 \times 10^{0}$ & $2.292702 \times 10^{-4}$ \\

140 & $3.614590 \times 10^{-4}$ & $1.665336 \times 10^{0}$ & $2.134966 \times 10^{-4}$ \\

    \bottomrule
  \end{tabular*}
  \label{tab:Tab4-7}  
\end{table}

Table~\ref{tab:Tab4-8} compares the reconstruction accuracy of the interface flux $\sigma$ obtained by Adam and L-BFGS. In this experiment, the exact flux contains zero or near-zero values on the spherical interface. Therefore, pointwise relative errors may become unstable, since the denominator in the relative error can be close to zero. For this reason, we report absolute errors for the reconstructed flux in this three-dimensional example.

Under the same setting $h=0.4$ and $tol=10^{-3}$, L-BFGS achieves more accurate flux reconstruction than Adam. Specifically, the absolute $L^1$ error is reduced from $0.1103$ to $0.0750$, corresponding to a reduction of approximately $32.0\%$, while the absolute $L^\infty$ error decreases from $0.2710$ to $0.2338$, corresponding to a reduction of approximately $13.7\%$. Meanwhile, L-BFGS reduces the computational time from $242.8$ s
to $232.14$ s and the number of iterations from $153$ to $140$. Thus, in this experiment, L-BFGS achieves lower reconstruction errors with slightly less computational time and fewer iterations.

\begin{table}[H]
\centering
\caption{Comparison of computational cost and absolute flux reconstruction errors using Adam and L-BFGS for Experiment II. }
\label{tab:Tab4-8}

\renewcommand{\theadfont}{\normalsize\bfseries} 
\begin{tabular}{cclllll}
\toprule 
\RG{$tol$} & Mesh size & Optimizer & Time \RG{(s)} $\downarrow$ & Iterations $\downarrow$ & $\| {\sigma-\hat \sigma} \|_1$ $\downarrow$ & $\| {\sigma-\hat \sigma} \|_{\infty}$ $\downarrow$ \\
\midrule 

\multirow{2}{*}{$1 \times 10^{-3}$} 
& \multirow{2}{*}{0.4} 
& Adam & 242.8 & 153 & 0.1103 & 0.2710 \\
& & L-BFGS 
& \textbf{232.14} \perfdown{4.4\%}
& \textbf{140} \perfdown{8.5\%} 
& \textbf{0.0750}\perfdown{32.0\%} 
& \textbf{0.2338}\perfdown{13.7\%} \\

\bottomrule
\end{tabular}
\end{table}


\noindent\textbf{Effect of CR}.
For this three-dimensional case, we test the effect of the regularization term. 
The results are summarized in Table~\ref{tab:regularization_exp3}.
In this case, the regularization term again improves the reconstruction results. 
The computational cost for the conservation term in the three-dimensional case is slightly more expensive, 
resulting in a tiny increase in the computational time.
Despite this, the reduction in the error, especially in the $L^\infty$ norm\RG{,} is also significant,
demonstrating that the regularization term is beneficial for controlling the maximum reconstruction error in the three-dimensional case.
Together with the \RG{results of} Experiment I, these results confirm the effectiveness of incorporating the global conservation law as a physical regularization term.

\begin{table}[H]
  \centering
  \caption{Comparison of reconstruction results with and without CR for Experiment II. Absolute errors are reported for the reconstructed interface flux. 
  }
  \label{tab:regularization_exp3}

  \renewcommand{\theadfont}{\normalsize\bfseries}
  \begin{tabular}{clclll}
  \toprule 
  
  Model & Time \RG{(s)} $\downarrow$ & Iterations$\downarrow$ &
  $\|\sigma-\hat \sigma\|_1$ $\downarrow$ &
  $\|\sigma-\hat \sigma\|_{\infty}$ $\downarrow$ &
  $\|\sigma-\hat \sigma\|_{2}$ $\downarrow$ \\
  \midrule
  No CR 
  & \textbf{144.05} 
  & 80
  & 0.1022 
  & 0.4923 
  & 0.1387 \\

  CR 
  & 149.21\perfup{3.6\%} 
  & 80 
  & \textbf{0.0989}\perfdown{3.2\%} 
  & \textbf{0.3389}\perfdown{31.2\%} 
  & \textbf{0.1220}\perfdown{12.1\%} \\
  \bottomrule
  \end{tabular}
\end{table}

\begin{table}[H]
  \centering
  \caption{Comparison between the PINN-type baseline and the proposed LA-FEM method for the three-dimensional spherical interface problem. The table reports computational cost, evaluated residuals, and interface flux reconstruction errors under different training configurations. 
  For the PINN, $N_{\sigma}$ denotes additional sparse flux observations, and
$N_{pde}$ and $N_{bc}$ denote the numbers of collocation points used for the PDE residual and boundary residual terms during training, respectively.
  {For PINN, the number of potential observations is $N=N_{pde}$. 
  ``All'' denotes the full mesh or boundary node set, due the FEM nature.
  LA-FEM is trained once with $N=50$ potential observations, and $N_{pde}$ and $N_{bc}$ count the evaluation points for the corresponding residuals.}
 }
  \label{tab:Tab4-11}

  \resizebox{\textwidth}{!}{
    \begin{tabular}{cccccccccccccc}
      \toprule
      \multirow{2}{*}{\RG{$tol$}}
      & \multirow{2}{*}{Method} 
      & \multirow{2}{*}{$N_{pde}$} 
      & \multirow{2}{*}{$N_{bc}$} 
      & \multirow{2}{*}{$N_{\sigma}$} 
      & \multirow{2}{*}{Time \RG{(s)}}
      & \multirow{2}{*}{\RG{Iterations}}
      & \multicolumn{4}{c}{Residuals (Evaluated)} 
      & \multicolumn{3}{c}{$\sigma$ Reconstruction Errors} \\
      \cmidrule(lr){8-11} \cmidrule(lr){12-14}
       & & & & & & 
       & $l_{bc}$ & $l_{data}$ & $l_{pde}$ & $l_{Q}$ 
       & $L^{\infty}$ & $L^1$ & $L^2$ \\
      \midrule

      \multirow{3}{*}{$10^{-3}$} & \multirow{3}{*}{PINN}
       & All & All & -- & 39.0 & 298 & $6.98 \times 10^{-4}$ & $2.17 \times 10^{-3}$ & $3.29 \times 10^{-17}$ & $9.78 \times 10^{-4}$ & 1.18 & 0.56 & 0.65 \\
       & & 4000 & 1500 & -- & 27.5 & 337 & $6.48 \times 10^{-4}$ & $2.18 \times 10^{-3}$ & $7.88 \times 10^{-9}$ & $1.37 \times 10^{-4}$ & 1.18 & 0.57 & 0.65 \\
       & & 2000 & 500 & -- & \textbf{16.0} & 299 & $6.83 \times 10^{-4}$ & $2.36 \times 10^{-3}$ & $3.80 \times 10^{-8}$ & $2.66 \times 10^{-4}$ & 1.18 & 0.57 & 0.65 \\
      \midrule

      \multirow{3}{*}{$10^{-4}$} & \multirow{3}{*}{PINN}
       & All & All & -- & 674 & \multirow{3}{*}{$>5000$} & $3.75 \times 10^{-4}$ & $1.04 \times 10^{-3}$ & $4.88 \times 10^{-8}$ & $1.49 \times 10^{-3}$ & 1.10 & 0.53 & 0.61 \\
       & & 4000 & 1500 & -- & 407 & & $1.65 \times 10^{-3}$ & $6.55 \times 10^{-3}$ & $7.99 \times 10^{-9}$ & $2.84 \times 10^{-4}$ & 1.13 & 0.54 & 0.62 \\
       & & 1500 & 500 & -- & 417 & & $2.43 \times 10^{-5}$ & $1.82 \times 10^{-4}$ & $4.46 \times 10^{-5}$ & $6.02 \times 10^{-9}$ & 0.96 & 0.36 & 0.42 \\
      \midrule

      \multirow{3}{*}{$10^{-4}$} & \multirow{3}{*}{PINN}
       & All & All & \multirow{3}{*}{20} & 667 & \multirow{3}{*}{$>5000$} & $4.84 \times 10^{-4}$ & $1.38 \times 10^{-3}$ & $1.23 \times 10^{-9}$ & $5.41 \times 10^{-5}$ & 1.08 & 0.39 & 0.50 \\
       & & 4000 & 1500 & & 412 & & $4.01 \times 10^{-4}$ & $1.26 \times 10^{-3}$ & $3.24 \times 10^{-8}$ & $1.52 \times 10^{-3}$ & 1.70 & 0.40 & 0.53 \\
       & & 1500 & 500 & & 256 & & $3.18 \times 10^{-4}$ & $9.99 \times 10^{-4}$ & $3.69 \times 10^{-9}$ & $3.30 \times 10^{-3}$ & 1.95 & 0.42 & 0.56 \\
      \midrule

      \multirow{3}{*}{$10^{-3}$} & \multirow{3}{*}{LA-FEM}
       & All & All & \multirow{3}{*}{--} & \multirow{3}{*}{130.6} & \multirow{3}{*}{\textbf{80}} & $1.94 \times 10^{-5}$ & $\textbf{2.35} \times \textbf{10}^{\textbf{-5}}$ & $5.88 \times 10^{-30}$ & \multirow{3}{*}{$\textbf{3.71} \times \textbf{10}^{\textbf{-5}}$} & \multirow{3}{*}{\textbf{0.43}} & \multirow{3}{*}{\textbf{0.058}} & \multirow{3}{*}{\textbf{0.08}} \\
       & & 4000 & 1500 & & & & $\textbf{1.65} \times \textbf{10}^{\textbf{-5}}$ & $2.56 \times 10^{-5}$ & $5.92 \times 10^{-30}$ & & & & \\
       & & 2000 & 500 & & & & $2.23 \times 10^{-5}$ & $2.59 \times 10^{-5}$ & $\textbf{5.57} \times \textbf{10}^{\textbf{-30}}$ & & & & \\
      \bottomrule
    \end{tabular}
  }
\end{table}


\noindent\textbf{Comparison with a PINN-type method for 3D synthetic data.}
{Next, we compare LA-FEM with a PINN-type baseline for the three-dimensional spherical interface problem.}
{In this test, we keep the computational domain and interface of Experiment II and set $f=0$, $\beta^+=\beta^-=1$, $q=0$, and $u=0$ on $\partial\Omega$.
We prescribe $\sigma=-[\beta u_n]_\Gamma=-\sin(x+y+z)$ as in \eqref{eq: jump}.
Synthetic potential observations are sampled at nodes from a $P_1$ finite element reference solution on the tetrahedral mesh used for the LA-FEM solves.}
{The considered PINN represents the potential $u_{\mathrm{PINN}}$ by a single fully connected network with $\tanh$ activations across both subdomains.
It uses $-\nabla u_{\mathrm{PINN}}\cdot\boldsymbol n$ as a proxy for $\sigma$.
At unit diffusion, the two-sided flux jump of this smooth network is zero.}

Table~\ref{tab:Tab4-11} summarizes the quantitative results.
{The PINN uses a squared-Laplacian penalty for $l_{pde}$ and the mean squared deviation from the zero trace at sampled boundary nodes for $l_{bc}$.
The LA-FEM evaluation averages squared entries of the Dirichlet-constrained linear system residual for $l_{pde}$, which measures the accuracy of the linear solve.
Its boundary diagnostic averages squared nodal differences from the reference potential. 
We compare reconstruction accuracy using the interface flux errors.}


The results show that LA-FEM produces a more accurate reconstruction of the interface flux in this test. 
Using only sparse observations of the state variable, LA-FEM achieves much smaller reconstruction errors than {this PINN baseline}.
Adding additional sparse flux observations to the PINN training set improves its reconstruction accuracy, 
but the error remains larger than that obtained by LA-FEM in this experiment.


\begin{figure}[H]
    \centering

    \subfigure[PINN reconstruction]{
        \label{fig:PINN_3d_reconstruction}
        \includegraphics[width=0.31\textwidth]
        {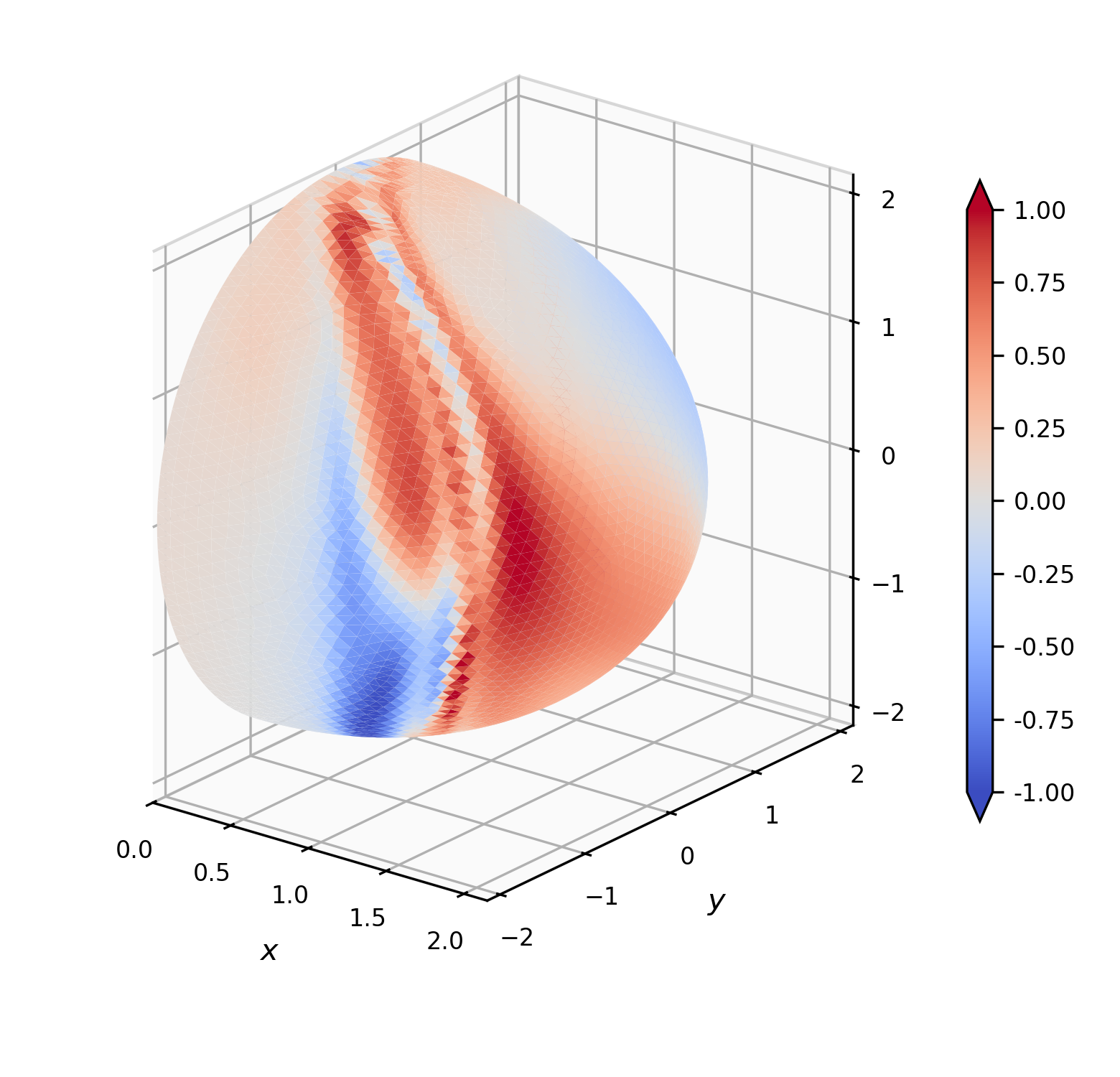}
    }
    \hfill
    \subfigure[LA-FEM reconstruction]{
        \label{fig:LAFEM_3d_reconstruction}
        \includegraphics[width=0.31\textwidth]
        {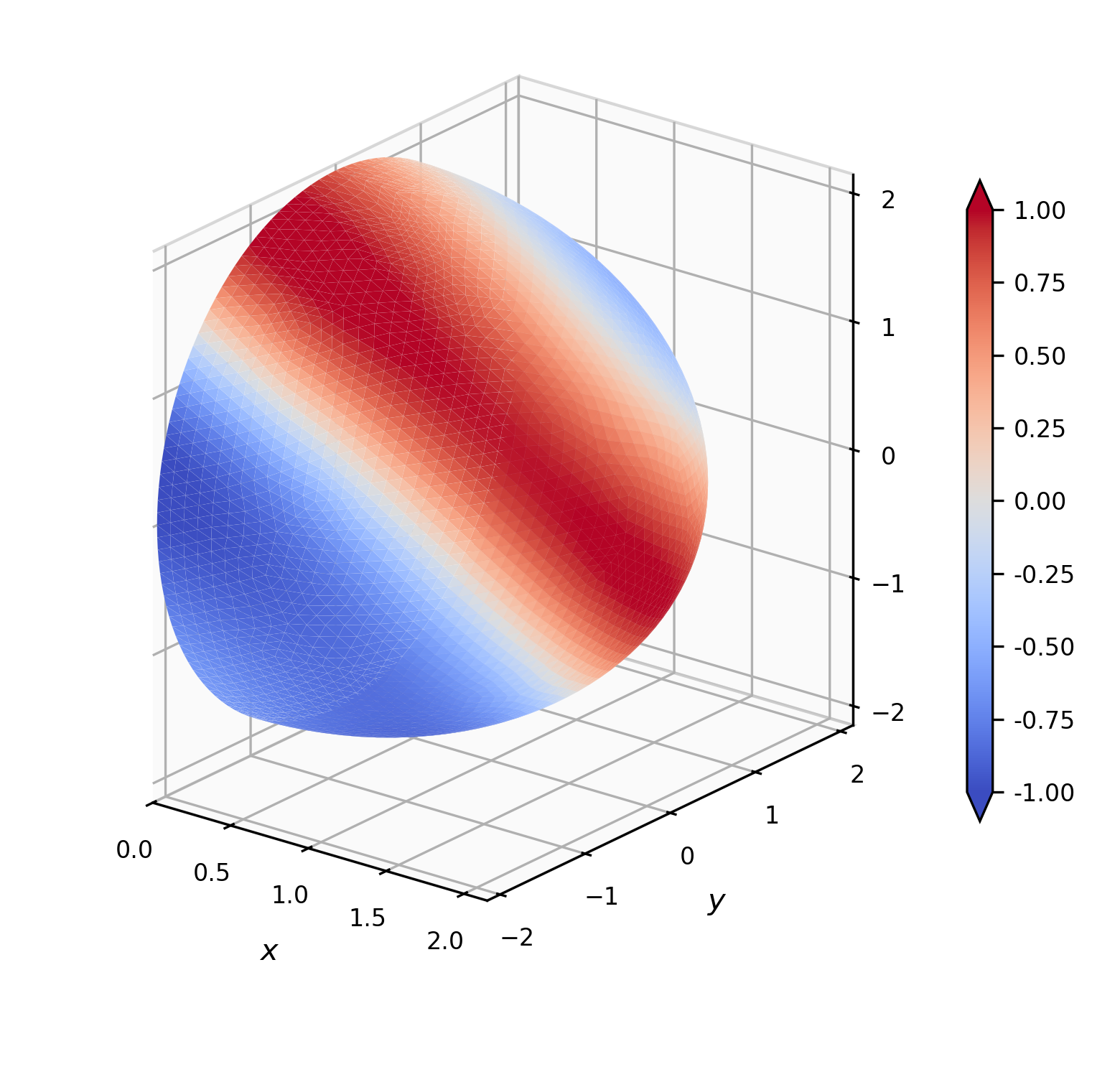}
    }
    \hfill
    \subfigure[\RG{Prescribed jump $-\sigma$}]{
        \label{fig:ground_truth_3d}
        \includegraphics[width=0.31\textwidth]
        {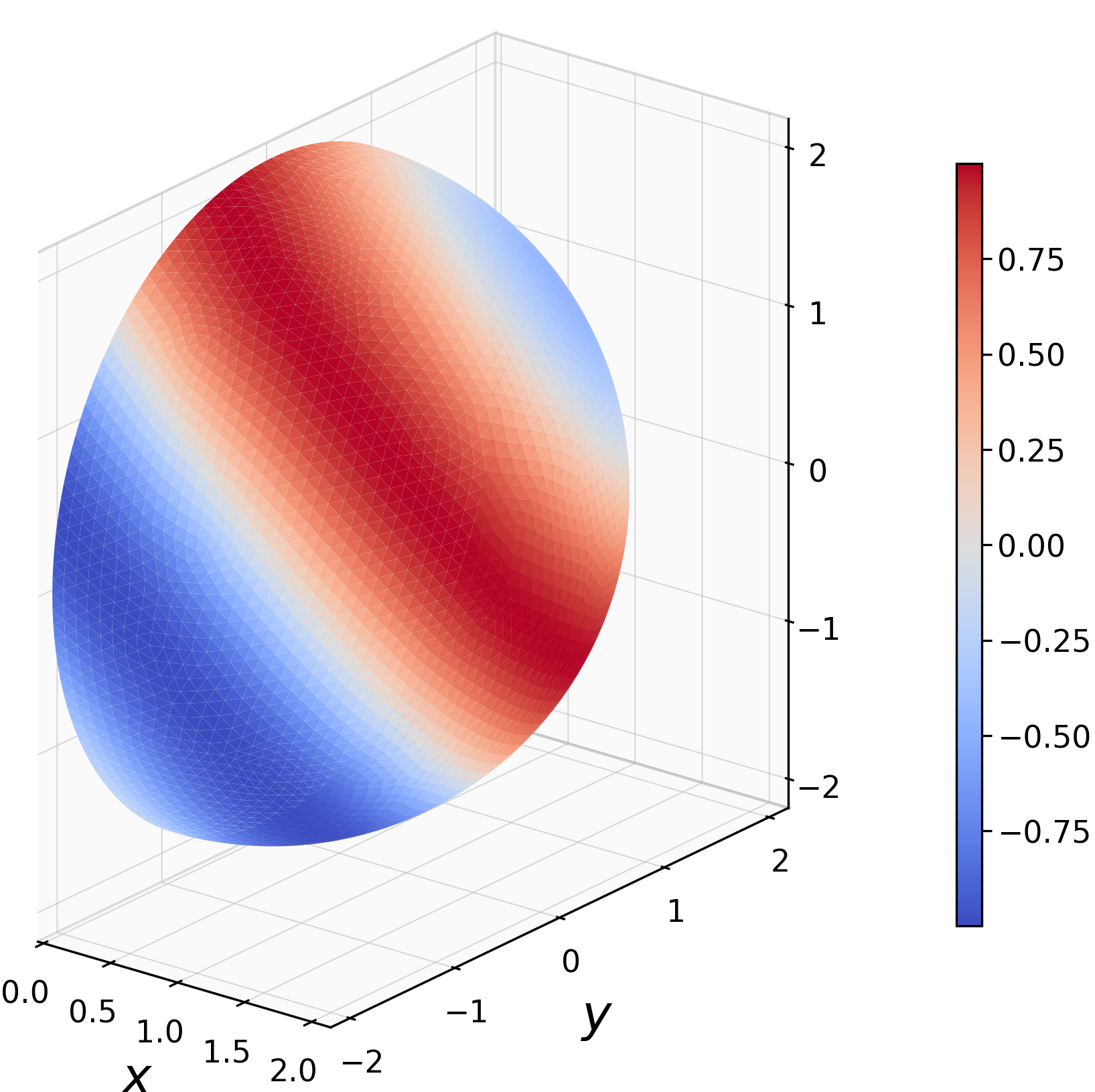}
    }

    \par\medskip
    \subfigure[Absolute error of PINN]{
        \label{fig:PINN_3d}
        \includegraphics[width=0.25\textwidth]
        {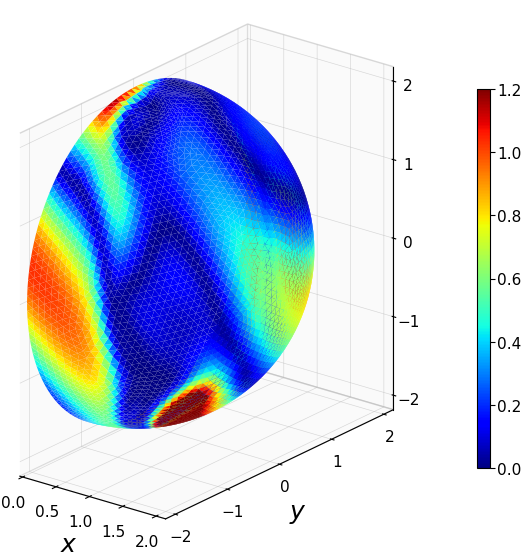}
    }
    \hspace{0.04\textwidth}
    \subfigure[Absolute error of LA-FEM]{
        \label{fig:LAFEM_3d}
        \includegraphics[width=0.25\textwidth]
        {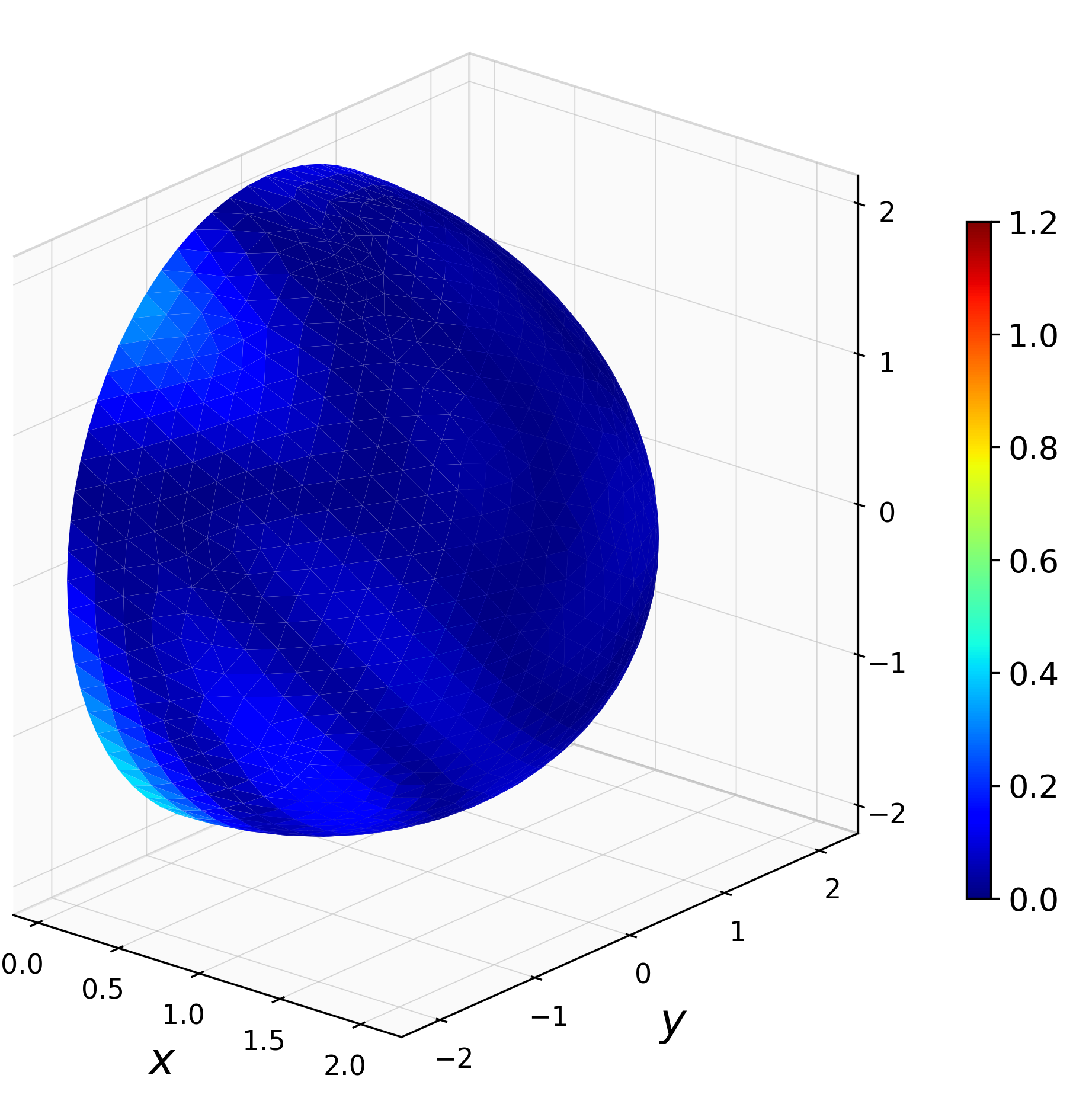}
    }

    \caption{
        Flux reconstruction on the spherical interface. The top row
        shows (a) the PINN reconstruction, (b) the LA-FEM reconstruction,
        and (c) the prescribed jump $-\sigma$ on a shared color
        scale. Panels (a) and (b) are from separate reruns. The bottom
        row shows the pointwise absolute errors from the original
        experiments for (d) PINN and (e) LA-FEM.
    }
    \label{fig:PINN_LAFEM_3d_results}
\end{figure}

Figure~\ref{fig:PINN_LAFEM_3d_results} provides a three-dimensional
visualization of the reconstruction results on the spherical interface.
The top row compares the prescribed jump $-\sigma$ in panel (c) with
the signed PINN and LA-FEM reconstructions from separate reruns in
panels (a) and (b). The bottom row shows the pointwise absolute errors
$|\sigma-\sigma_\theta|$ for two representative cases in
Table~\ref{tab:Tab4-11}.
Specifically, the PINN-type method in panel (d) corresponds to the case
with $tol=10^{-4}$ and $N_{\sigma}=20$, whereas panel (e) shows the LA-FEM result
reported in the same table.
The spatial error distributions in
Figure~\ref{fig:PINN_LAFEM_3d_results} are consistent with the quantitative
results in Table~\ref{tab:Tab4-11}. The selected PINN-type baseline in
panel (d) exhibits relatively large errors over several regions of the
spherical interface. In contrast, the LA-FEM result in panel (e) shows
smaller error magnitudes over most of the interface. 
These results indicate that, for the present test, coupling the neural-network flux parameterization with the
finite element forward solver yields a more accurate reconstruction of the
interface flux.

\subsection[Robustness study and regularization]{\RG{Robustness} study and regularization}
\label{sec:measurement_distance}

In this \RG{subsection}, we study how measurement noise and sensor distance affect recovery of the
flux $\sigma(x,y)=2x/a$ for the grounded cylinder of radius $a=2.1$ in Section~\ref{sec:Experiment I}. 
We \RG{consider three sensor-distance configurations. The} near, middle, and far sensor bands have radial distances $\sqrt{x^2+y^2}-a$ in $[0.25,0.75]$, $[1.5,2.0]$, and $[4.0,4.5]$, respectively.
We divide the angular range $[-0.9,0.9]$ radians into ten equal sectors.
Within each sector, we split the band's distance range from the cylinder surface
into five equal parts and place one sensor at random in each part.
This gives $N=10\times5=50$ sensors per band. 
\RG{Corresponding sensors in the three bands} have the same angle and the same radial offset from the inner edge of their band.

Let $u^{\rm true}$ denote the true data associated with the exact flux $\sigma$. 
At each measurement location $x_i$, we generate the observation $u_i$
in~\eqref{eq:loss_lafem} by
\[
  u_i = u^{\rm true}(x_i)(1+\delta\varepsilon_i),
  \qquad i=1,\ldots,N,
\]
where the $\varepsilon_i$ are independent standard normal variables and $\delta=1\%,5\%,10\%$ is the noise level. 
LA-FEM, PINN, and FEM use the same observations and boundary values.
They impose the discrete counterpart of the total-flux constraint~\eqref{eq_flux_constraint} exactly, with prescribed
total $Q_{\Sigma,h}$ on $\Gamma_h$.

\begin{table}[!htbp]
  \centering
  \caption{Absolute flux errors at the 96 interface points for the first realization of each setting.
  Beneath each LA-FEM value, the left and right arrows give the percentage reductions relative to
  PINN and regularized FEM, respectively. The last row compares the nine-case averages.}
  \label{tab:distance_three_methods_first_realization}
  \small
  \setlength{\tabcolsep}{3pt}
  \renewcommand{\arraystretch}{0.94}
  \newcommand{\errorreductions}[2]{{\scriptsize\color{red}%
    \(\downarrow\,#1\%\)\hspace{0.25em}\(\downarrow\,#2\%\)}}
  \begin{tabular}{@{}llcccrrrrrr@{}}
    \toprule
    & & \multicolumn{3}{c}{Regularized LA-FEM} & \multicolumn{3}{c}{PINN}
        & \multicolumn{3}{c}{Regularized FEM} \\
    \cmidrule(lr){3-5}\cmidrule(lr){6-8}\cmidrule(lr){9-11}
    Sensors & $\delta$ & Mean & Max. & RMS & Mean & Max. & RMS & Mean & Max. & RMS \\
    \midrule
    Near & 1\% & \textbf{0.0178} & \textbf{0.0313} & \textbf{0.0196} & 0.0481 & 0.0951 & 0.0542 & 0.0561 & 0.1727 & 0.0670 \\[-2pt]
     & & \errorreductions{63.1}{68.4} & \errorreductions{67.1}{81.9} & \errorreductions{63.8}{70.7} \\
     & 5\% & \textbf{0.0082} & \textbf{0.0320} & \textbf{0.0104} & 0.0364 & 0.0692 & 0.0413 & 0.0526 & 0.1718 & 0.0652 \\[-2pt]
     & & \errorreductions{77.5}{84.4} & \errorreductions{53.8}{81.4} & \errorreductions{74.8}{84.0} \\
     & 10\% & \textbf{0.0047} & \textbf{0.0112} & \textbf{0.0054} & 0.0421 & 0.0735 & 0.0477 & 0.0538 & 0.1641 & 0.0664 \\[-2pt]
     & & \errorreductions{88.8}{91.2} & \errorreductions{84.7}{93.2} & \errorreductions{88.8}{91.9} \\
    \midrule
    Middle & 1\% & \textbf{0.0285} & \textbf{0.0722} & \textbf{0.0326} & 0.0712 & 0.1422 & 0.0816 & 0.0999 & 0.3413 & 0.1240 \\[-2pt]
     & & \errorreductions{60.0}{71.5} & \errorreductions{49.2}{78.9} & \errorreductions{60.1}{73.7} \\
     & 5\% & \textbf{0.0206} & \textbf{0.0541} & \textbf{0.0236} & 0.0730 & 0.1331 & 0.0832 & 0.0785 & 0.2527 & 0.0945 \\[-2pt]
     & & \errorreductions{71.7}{73.7} & \errorreductions{59.4}{78.6} & \errorreductions{71.6}{75.0} \\
     & 10\% & \textbf{0.0151} & \textbf{0.0480} & \textbf{0.0182} & 0.1197 & 0.1791 & 0.1309 & 0.0801 & 0.2221 & 0.0945 \\[-2pt]
     & & \errorreductions{87.4}{81.1} & \errorreductions{73.2}{78.4} & \errorreductions{86.1}{80.7} \\
    \midrule
    Far & 1\% & \textbf{0.0079} & \textbf{0.0190} & \textbf{0.0095} & 0.0728 & 0.1487 & 0.0831 & 0.0756 & 0.2891 & 0.0969 \\[-2pt]
     & & \errorreductions{89.2}{89.6} & \errorreductions{87.2}{93.4} & \errorreductions{88.5}{90.2} \\
     & 5\% & \textbf{0.0608} & \textbf{0.1249} & \textbf{0.0679} & 0.0905 & 0.1974 & 0.1055 & 0.0750 & 0.3403 & 0.1015 \\[-2pt]
     & & \errorreductions{32.9}{19.0} & \errorreductions{36.8}{63.3} & \errorreductions{35.6}{33.0} \\
     & 10\% & \textbf{0.0223} & \textbf{0.0650} & \textbf{0.0262} & 0.1180 & 0.2515 & 0.1335 & 0.2232 & 0.5095 & 0.2513 \\[-2pt]
     & & \errorreductions{81.1}{90.0} & \errorreductions{74.1}{87.2} & \errorreductions{80.4}{89.6} \\
    \midrule
    \multicolumn{2}{l}{All settings} & \textbf{0.0206} & \textbf{0.0508} & \textbf{0.0237} & 0.0746 & 0.1433 & 0.0846 & 0.0883 & 0.2737 & 0.1068 \\[-2pt]
     & & \errorreductions{72.3}{76.6} & \errorreductions{64.5}{81.4} & \errorreductions{71.9}{77.8} \\
    \bottomrule
  \end{tabular}
\end{table}


\begin{figure}[t]
  \centering
  \includegraphics[width=0.7\linewidth]{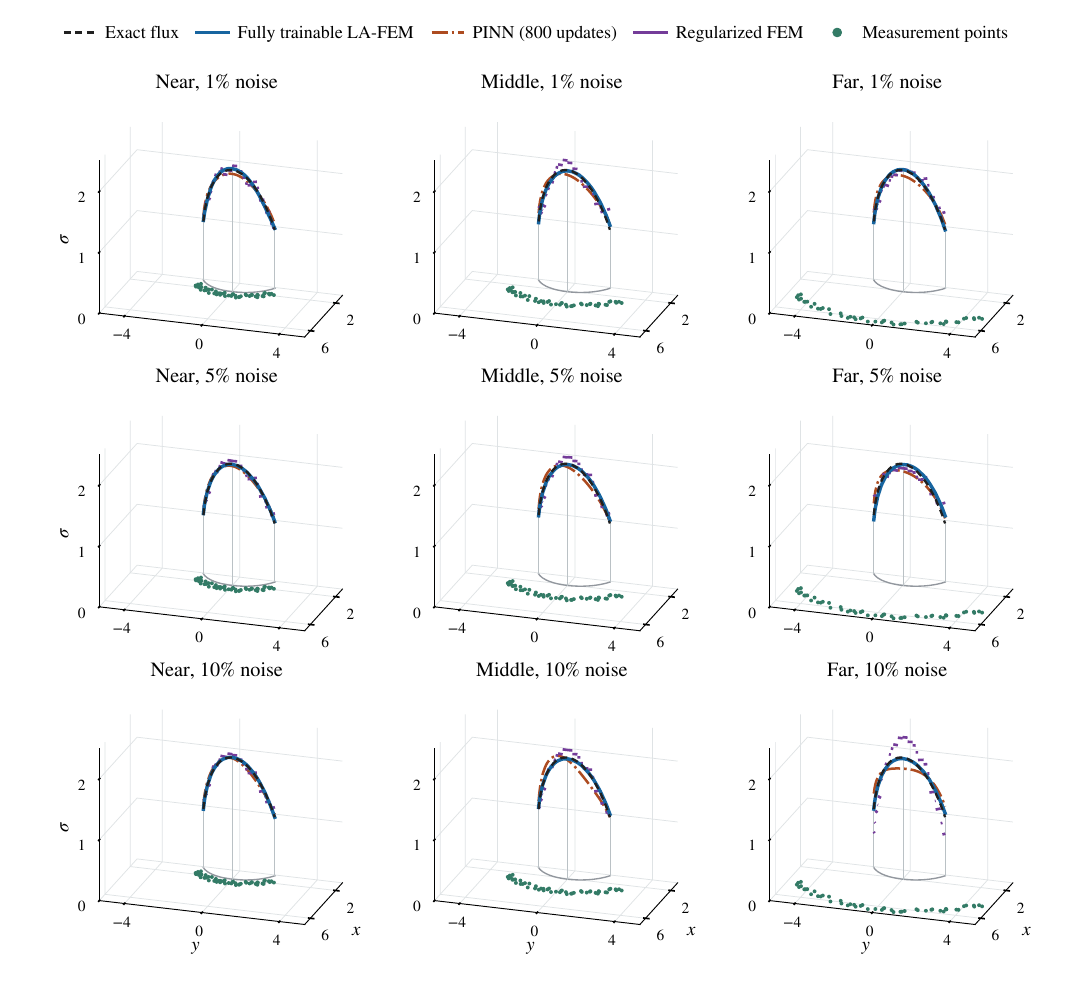}
  \caption{Exact and reconstructed interface fluxes.
  Columns show the near, middle, and far sensor configurations. Rows give
  $1\%$, $5\%$, and $10\%$ noise. Height above
  $\Gamma_h$ gives the flux. The regularized FEM flux is constant on each
  interface edge. Dots in the plane $z=0$ mark the locations of the
  potential measurements.}
  \label{fig:distance_lafem_pinn}
\end{figure}

For a trial flux $\sigma_{\boldsymbol\theta}$, let $u_h(\boldsymbol\theta)$
be the finite element solution of~\eqref{eq: discrete_weak} with the
prescribed Dirichlet data. 
Let $L=|\Gamma_h|$ and $\mu=Q_{\Sigma,h}/L$ denote the interface length
and prescribed mean flux. Let $\xi_j$ be the $j$th of the 96 interface
quadrature points (four per edge), ordered by arc length $s_j$.
Writing
$u_h=u_h(\boldsymbol\theta)$, we define the flux and state smoothness penalties
and the weight-decay penalty
\begin{equation}
\label{eq:distance_penalties}
\begin{aligned}
 R_\Gamma(\sigma_{\boldsymbol\theta})&=\frac{L}{\mu^2}\sum_{j=1}^{95}
    \frac{|\sigma_{\boldsymbol\theta}(\xi_{j+1})-\sigma_{\boldsymbol\theta}(\xi_j)|^2}{s_{j+1}-s_j},\\
 R_\Omega(u_h)&=\sum_{e\in\mathcal E_h^\circ}
             \frac{|e|}{d_e}
             \bigl[(\nabla u_h|_{T_e^+}-\nabla u_h|_{T_e^-})
                              \cdot\boldsymbol n_e\bigr]^2.
\end{aligned}
\end{equation}
Here $\mathcal E_h^\circ$ consists of interior edges within each subdomain,
$T_e^\pm$ are the adjacent triangles, and $d_e$ is the distance between
their centroids measured along the unit normal $\boldsymbol n_e$. The first
penalty smooths the flux along $\Gamma_h$. The second smooths the normal
derivative across interior edges of each subdomain. The third penalizes
the weights and biases of the neural network.
We compute the reconstructed flux
$\widehat\sigma=\sigma_{\boldsymbol\theta^*}$ from
\begin{equation}
\label{eq:distance_lafem_objective}
 \boldsymbol\theta^*=\operatorname*{arg\,min}_{\boldsymbol\theta}
 \left\{\mathcal J(\sigma_{\boldsymbol\theta})
 +\rho_{S} R_\Gamma(\sigma_{\boldsymbol\theta})
 +\rho_{\Omega} R_\Omega(u_h(\boldsymbol\theta))
 +\rho_{\mathrm{wd}} R_{\mathrm{wd}}(\boldsymbol\theta)
 \right\}.
\end{equation}
Here $\rho_{S}$, $\rho_{\Omega}$, and $\rho_{\mathrm{wd}}$ are the penalty weights.
For Table~\ref{tab:distance_three_methods_first_realization}, we take $\rho_S=0.001$ and
set $\rho_\Omega=\rho_{\mathrm{wd}}$ to $0.070$, $0.040$, and $0.005$ for the near,
middle, and far sensors, respectively, at all three noise levels.
Each LA-FEM reconstruction starts from the zero parameters and uses 10 L-BFGS
updates with all 50 observations. 
Table~\ref{tab:distance_three_methods_first_realization} shows that LA-FEM has smaller mean,
maximum, and root mean square flux errors than both PINN and the classical FEM in all nine settings.
Figure~\ref{fig:distance_lafem_pinn} shows the profiles for the first realization.

\bibliographystyle{plain}
\bibliography{bibXZ}

\appendix
\section{Implementation of LA-FEM in FEALPy}
\label{app:bm_module}

The fully tensorized workflow derived in Section~\ref{subsec: tensorized_fem} is implemented using the LA-FEM modules within FEALPy. To efficiently bridge the gap between the numerical solver and neural networks, we utilize FEALPy's Backend Manager (\textbf{bm}) module.

\begin{lstlisting}[language=Python]
from fealpy.backend import backend_manager as bm
bm.set_backend('pytorch') 
\end{lstlisting}

We implement the complete forward solver in the class \textbf{InterfacePoissonLFEMModel}. This class centralizes mesh generation, space definition, and matrix assembly, ensuring the code remains clean and maintainable. Given necessary parameters such as \texttt{level\_function} and \texttt{mesh}, the elliptic interface problem can be solved with clear code. We have integrated InterfacePoissonLFEMModel into FEALPy's Model module, which already supports various equations like Poisson, Navier-Stokes, and Helmholtz. \RG{The \textbf{bm} module provides a common interface for NumPy and PyTorch operations, with CPU and GPU support through the PyTorch backend.}

\begin{lstlisting}[language=Python]
from fealpy.fem import InterfacePoissonLFEMModel
model = InterfacePoissonLFEMModel(level_function)
model.set_pde(interfacefunction)
model.set_init_mesh(mesh)
model.solve.set('spsolve')
model.run['uniform_refine']()
\end{lstlisting}

Within the InterfacePoissonLFEMModel, we construct linear forms using differentiable components to preserve the computational graph. Specifically, we designed the \textbf{InterFaceSourceIntegrator} to handle the interface conditions. In this integrator, \textbf{einsum} operations are employed to \RG{compute the contributions of the predicted flux $\sigma_{\boldsymbol\theta}$ to the interface load vector $\mathbf b_\Gamma(\boldsymbol\theta)$. The linear form assembles these contributions into \texttt{f} in the code below.} This allows gradients to flow back automatically from the solution $u_h$ to the neural network parameters. Furthermore, the object-oriented design provides the flexibility to handle complex interface conditions. The learnable flux \RG{$\sigma_{\boldsymbol\theta}$} is injected specifically via the InterFaceSourceIntegrator, ensuring that the background physics are \rev{enforced at the discrete level} while the unknown interface behavior is learned from data.

\begin{lstlisting}[language=Python]
lform = LinearForm(space)
lform.add_integrator(InterFaceSourceIntegrator(flux, threshold=InterfaceEdge))
f = lform.assembly()
\end{lstlisting}

The variational form is constructed by calling \textbf{bform.add\_integrator} for the diffusion term and \textbf{lform.add\_integrator} for the source terms. Additionally, the bilinear form object supports batch computation, as detailed in~\RG{\cite{2026ZhengWeiCaoGuo}}. The source code for FEALPy is available at \url{https://github.com/weihuayi/fealpy}. The code for the InterfacePoissonLFEMModel can be found at \url{https://github.com/weihuayi/fealpy/blob/master/fealpy/fem/interface_poisson_lfem_model.py}.
The implementation of the present work, including LA-FEM, is available at \url{https://github.com/Awww-nanguasu/LAFEM}. 


\end{document}